\documentclass[11pt]{amsart}
\usepackage[T1]{fontenc}
\usepackage{xcolor}
\usepackage{lmodern,amsmath,amssymb,amsthm,mathtools,microtype,geometry,hyperref}
\hypersetup{colorlinks=true,linkcolor=blue,citecolor=blue,urlcolor=blue}
\newtheorem{theorem}{Theorem}[section]
\newtheorem{proposition}[theorem]{Proposition}
\newtheorem{lemma}[theorem]{Lemma}
\newtheorem{corollary}[theorem]{Corollary}
\theoremstyle{remark}
\newtheorem{remark}[theorem]{Remark}
\numberwithin{equation}{section}
\DeclareMathOperator{\Hess}{Hess}
\DeclareMathOperator{\divg}{div}
\DeclareMathOperator{\tr}{tr}
\DeclareMathOperator{\cof}{cof}
\DeclareMathOperator{\Lip}{Lip}
\DeclareMathOperator{\spt}{spt}
\newcommand{\HH}{\mathbb H}
\newcommand{\RR}{\mathbb R}
\newcommand{\dd}{\mathrm d}
\newcommand{\ip}[2]{\langle #1,#2\rangle}
\newcommand{\iL}[2]{\langle #1,#2\rangle_L}
\newcommand{\dV}{\,\dd V}
\newcommand{\dA}{\,\dd A}
\title[Sharp Euclidean Michael-Simon inequality in hyperbolic space]{The ABP method in hyperbolic space and the sharp Euclidean Michael-Simon inequality}
\author[Debora Impera]{Debora Impera}
\address[Debora Impera]{Dipartimento di Scienze Matematiche ``Giuseppe Luigi Lagrange", Politecnico di Torino, Corso Duca degli Abruzzi, 24, Torino, Italy, I-10129}
\email{debora.impera@polito.it}

\author[Michele Rimoldi]{Michele Rimoldi}
\address[Michele Rimoldi]{Dipartimento di Scienze Matematiche ``Giuseppe Luigi Lagrange", Politecnico di Torino, Corso Duca degli Abruzzi, 24, Torino, Italy, I-10129}
\email{michele.rimoldi@polito.it}

\author[Giona Veronelli]{Giona Veronelli}
\address[Giona Veronelli]{Dipartimento di Matematica e Applicazioni, Universit\`a di Milano Bicocca, via R. Cozzi 53, I-20126 Milano, Italy}
\email{giona.veronelli@unimib.it}

\date{\today}

\begin{document}

\thanks{D. Impera and M. Rimoldi are partially supported by INdAM-GNSAGA, G. Veronelli is partially supported by INdAM-GNAMPA}
\begin{abstract}
We establish the Michael-Simon inequality with the sharp Euclidean constant for immersed submanifolds of hyperbolic space in codimensions one through four. To this end, we develop a new approach to the Alexandrov-Bakelman-Pucci method in negative curvature, replacing the large-scale Jacobian comparison by a combination of Riemannian Monge-Amp\`ere estimates and a small-scale analysis of the ABP map. The key geometric ingredient is a lower bound for the Monge-Amp\`ere mass of convex functions, derived from curvature identities for Hessian cofactor fields. Together with a regularization procedure exploiting the symmetries of hyperbolic space, this allows us to overcome the obstruction to Brendle's Riemannian argument posed by negative curvature and to recover the sharp Euclidean constant.
\end{abstract}
\maketitle

\section{Introduction}
The Michael-Simon inequality extends the Euclidean $L^1$-Sobolev inequality to submanifolds, with a term involving their mean curvature. In its classical form, for a compact $n$-dimensional submanifold
$\Sigma$ of $\RR^{n+m}$, $n\geq2$, and a positive smooth function $h$, it gives
\[
 \int_\Sigma\bigl(|\nabla^\Sigma h|+h|H|\bigr)\dV
 +\int_{\partial\Sigma}h\dA
 \ge C(n,m)
 \left(\int_\Sigma h^{n/(n-1)}\dV\right)^{(n-1)/n},
\]
where $H$ is the trace of the second fundamental form and the positive constant is independent of the submanifold. This inequality follows from the work of Michael-Simon \cite{MS} and Allard \cite{Allard}. Hoffman-Spruck \cite{HS,HScorrection} extended it to Riemannian ambient manifolds under curvature and injectivity radius assumptions.

In Euclidean space, Brendle \cite{Brendle} proved that, in codimensions one and two, one can take $C(n,m)=n\omega_n^{1/n}$ and replace
$|\nabla^\Sigma h|+h|H|$ by the smaller quantity $\sqrt{|\nabla^\Sigma h|^2+h^2|H|^2}$, where $\omega_n$ denotes the volume of the Euclidean unit ball. For minimal submanifolds and $h=1$, this gives the Euclidean isoperimetric inequality. Brendle's original proof uses the Alexandrov-Bakelman-Pucci method, following Cabr\'e's Neumann approach to Euclidean isoperimetry; see \cite{Cabre,CRS}. He subsequently adapted this method to ambient manifolds with nonnegative sectional curvature, obtaining inequalities involving their asymptotic volume ratio \cite{BrendleRiem}. Optimal transport provides another approach to submanifold inequalities: see Castillon \cite{Castillon} and the alternative proof of the sharp codimension-two geometric inequality by Brendle-Eichmair \cite{BE}. More recently, Han-Xu \cite{HanXu} combined the ABP method with optimal transport to establish the sharp Euclidean inequality in codimensions three and four.

The aim of this paper is to prove the same strengthened $L^1$-inequality, with the sharp Euclidean constant, for immersed submanifolds of hyperbolic space in codimensions one through four. To this end, we develop the ABP strategy in the setting of constant negative curvature. While the choice of the Neumann problem and the resulting upper bound for the determinant of the contact matrix follow Brendle's Euclidean argument, the geometric part of the proof requires a different approach, as we explain below.

Throughout the paper, $\HH^d$ has sectional curvature $-1$ and $\omega_d=|B_1(0)\subset\RR^d|$. For an $n$-dimensional submanifold $\Sigma$ isometrically immersed in $\HH^{n+m}$, we denote by $II$ its second fundamental form and by $H=\tr II$ its mean curvature vector. Our main result is the following.

\begin{theorem}\label{thm:compact}
Let $n\geq 2$ and $m\in\{1,2,3,4\}$. Let $\Sigma^n$ be a compact smooth manifold, with possibly empty smooth boundary, isometrically immersed in $\HH^{n+m}$. Then, for every nonnegative $h\in C^\infty(\Sigma)$,
\begin{equation}\label{eq:compact}
 \int_\Sigma\sqrt{|\nabla^\Sigma h|^2+h^2|H|^2}\dV
 +\int_{\partial\Sigma}h\dA
 \geq n\omega_n^{1/n}
 \left(\int_\Sigma h^{n/(n-1)}\dV\right)^{(n-1)/n}.
\end{equation}
The constant is optimal.
\end{theorem}

By applying Theorem \ref{thm:compact} to a relatively compact smooth domain containing the support of the test function, we obtain the following Michael-Simon inequality.

\begin{corollary}\label{thm:global}
Let $n\geq 2$ and $m\in\{1,2,3,4\}$. Let $\Sigma^n$ be a smooth manifold without boundary isometrically immersed in $\HH^{n+m}$. Then, for every nonnegative $h\in C_c^\infty(\Sigma)$,
\begin{equation}\label{eq:global}
 \int_\Sigma\sqrt{|\nabla^\Sigma h|^2+h^2|H|^2}\dV
 \geq n\omega_n^{1/n}
 \left(\int_\Sigma h^{n/(n-1)}\dV\right)^{(n-1)/n}.
\end{equation}
The constant is optimal.
\end{corollary}

In particular, taking $h\equiv 1$ in Theorem \ref{thm:compact}, we obtain the isoperimetric inequality
\[
 |\partial\Sigma|\geq
 n\omega_n^{1/n}|\Sigma|^{(n-1)/n}
\]
for compact minimal submanifolds of $\HH^{n+m}$ in codimensions
one through four.

The optimality of the constants follows by considering small geodesic balls in a totally geodesic copy of $\HH^n$ and, in the compactly supported case, smooth approximations of their characteristic functions.

Other sharp Michael-Simon type inequalities in hyperbolic space have been obtained by Cui-Zhao \cite{CuiZhao,CuiZhao2026} for horospherically convex or star-shaped hypersurfaces and under suitable assumptions on the radial test functions. Their inequalities involve the weight $\cosh r$ and an additional ambient derivative term. In the $L^2$ setting, Case-Mengesha established in \cite[Corollary 1.4]{CaseMengesha} a sharp Michael-Simon inequality for submanifolds of simply connected space forms in arbitrary codimension and dimension $n\geq 3$. A sharp $L^2$-Michael-Simon inequality for hypersurfaces in Cartan-Hadamard manifolds is also obtained in \cite[Theorem 3.1]{OpenAICH}. Agnoletto-da Silva-Nardulli-Resende \cite[Theorem 1.4 and Appendix B]{ADNR} extend this quadratic inequality to embedded oriented hypersurfaces in noncollapsing Alexandrov spaces with global two-sided curvature bounds and nonpositive upper curvature bound. In contrast to the $L^1$ inequality proved here, these $L^2$ estimates do not directly yield isoperimetric inequalities by approximation of characteristic functions.

Applying Theorem \ref{thm:compact} to a domain in a totally geodesic copy of $\HH^n$, with $h\equiv 1$, yields the isoperimetric inequality with the Euclidean constant. Moreover, our proof shows that equality cannot occur.

\begin{corollary}\label{cor:iso}
For every $n\geq 2$ and every nonempty smooth bounded domain $\Omega\Subset\HH^n$,
\begin{equation}\label{eq:iso}
 |\partial\Omega|^n>n^n\omega_n|\Omega|^{n-1}.
\end{equation}
The constant $n^n\omega_n$ is optimal and is approached by geodesic balls whose radii tend to zero.
\end{corollary}

Inequality \eqref{eq:iso} is a consequence of the classical isoperimetric inequality in hyperbolic space, which gives the stronger lower bound attained by geodesic balls of prescribed volume. It also follows from the work of Ghomi-Spruck \cite[Corollary 5.2 and Theorem 7.1]{GS}, who extend to arbitrary dimensions the implication from
the total curvature inequality to the isoperimetric inequality established by Kleiner \cite{Kleiner} in dimension three. We also refer to the recent developments on the generalized Cartan-Hadamard conjecture in \cite{ADNR,OpenAICH}. An earlier application of the ABP method to the isoperimetric problem in two-dimensional Cartan-Hadamard manifolds is due to Serra and Teixid\'o \cite{ST}, whose unpublished work is reported in \cite{Cabre}. In the present paper, \eqref{eq:iso} will be deduced directly from our ABP argument for submanifolds; see also Remark \ref{rem:AltProofDom}. 
\medskip

Since Brendle's work, the Riemannian ABP method has been developed in several directions. These include Michael-Simon inequalities under intermediate Ricci curvature assumptions \cite{MaWu}, as well as weighted Sobolev inequalities. In the weighted setting, integrals are taken with respect to $e^{-f}\dV$, and the curvature
assumptions involve either a nonnegative finite-dimensional Bakry-\'Emery Ricci tensor \cite{Johne} or a nonnegative $\infty$-Bakry-\'Emery Ricci tensor with bounded potential $f$ \cite{IRV_Kato}. Other extensions include isoperimetric inequalities on manifolds with sufficiently small elliptic Kato constant of the negative part of the Ricci curvature \cite{IRV_Kato} or with asymptotically nonnegative sectional curvature \cite{IPRV_Asymptotic}, as well as Sobolev and Michael-Simon type inequalities under volume
noncollapsing assumptions \cite{IRV_LocalABP}.

To explain how our approach differs from Brendle's, recall that in \cite{BrendleRiem} the ABP map is constructed at a scale determined by a parameter $r>0$. Nonnegative Ricci curvature in the intrinsic case and nonnegative sectional curvature in the submanifold case allow one to obtain polynomial upper bounds in $r$ for the Jacobian determinant of this map on the contact set. Letting $r$ go to infinity then leads to sharp Sobolev and Michael-Simon inequalities involving the asymptotic volume ratio.

In hyperbolic space, the Jacobi field estimates in Brendle's argument lead to exponential rather than polynomial bounds in $r$ for the Jacobian determinant of the ABP map. The passage to the limit as $r\to\infty$ does not directly yield the sharp inequality considered here. Our approach exploits negative curvature in a different way, using its contribution to the divergence of a Hessian cofactor field to obtain a lower bound for the Monge-Amp\`ere mass of suitable convex functions on the ambient space. We then relate this estimate to the normal contact set by means of an ABP map at a scale tending to zero.
\medskip

As in Brendle's argument, after normalizing $h$ we solve the Neumann problem
\[
 \begin{cases}
 \divg^\Sigma(h\nabla^\Sigma u)
 =nh^{n/(n-1)}-\sqrt{|\nabla^\Sigma h|^2+h^2|H|^2},
 &\text{in }\Sigma,\\
 \partial_\eta u=1,&\text{on }\partial\Sigma,
 \end{cases}
\]
where $\eta$ denotes the outward-pointing unit normal vector field to $\partial\Sigma$ in $\Sigma$. On the normal contact set, the equation yields the same upper bound for the determinant of the contact matrix $B_y=\Hess^\Sigma u-\ip{II}{y}$ as in the Euclidean case. As in Brendle's proof, recovering the sharp constant requires
integration over thin annuli. The main difficulty is thus to establish an integral lower bound for $\det B_y$ on the regions where $|\nabla^\Sigma u+y|$ lies between two prescribed values. For codimension four we shall also need to compare the masses on adjacent annuli.

The geometric ingredient of our proof relies on Reilly's identities for Newton operators \cite{Reilly}, in the Hessian cofactor formulation of Ghomi-Spruck
\cite[Lemmas 4.1-4.4]{GS}. In hyperbolic space, the normalized cofactor field associated with a smooth function with positive definite Hessian has positive divergence away from its critical points, and its flux through a regular level set of the function equals the total Gauss-Kronecker curvature of the level set.
The monotonicity of total curvature for convex hypersurfaces bounding nested domains in hyperbolic space was proved by Borb\'ely \cite{Borbely}; see also \cite[Corollary 5.2]{GS} and the extension in \cite{GhomiStav} to Cartan-Hadamard manifolds whose sectional curvature is constant near the outer hypersurface.
Combining the lower bound for the total curvature with the divergence theorem and the coarea formula applied to
$|\nabla f|$, we establish the following estimate for geodesically convex functions $f\in C^{1,1}_{\mathrm{loc}}(\HH^d)$, $d\geq 2$, satisfying $f(z)=d(p,z)+O(1)$ for some $p\in\HH^d$:
\[
 \int_{\{s<|\nabla f|<t\}}\det(\mathrm{hess}\,f)\dV
 \geq\omega_d(t^d-s^d),\qquad 0<s<t<1.
\]

To exploit this estimate, we consider the envelope of geodesically convex one-Lipschitz functions on the ambient space lying below $u$ along $\Sigma$. Since this envelope need not have the required regularity, we replace the constraint of lying below $u$ along $\Sigma$ by a regularized constraint defined on the whole ambient space. By exploiting the invariance of the hyperbolic metric under isometries, we prove that the resulting convex envelope is $C^{1,1}_{\mathrm{loc}}$. Moreover, its Hessian determinant vanishes almost everywhere outside the contact set with the regularized constraint. The above estimate thus provides a lower bound for the Monge-Amp\`ere mass concentrated on this contact set. In this regard, we note that, in the case of domains, Serra-Teixid\'o \cite{ST} already use the convex envelope of the Neumann solution with Lipschitz constant at most one and exploit the degeneracy of its Hessian away from the contact set.

To transfer the ambient estimate to the normal bundle of $\Sigma$, we consider the ABP map
\[
 \Phi_\varepsilon(x,y)
 =\exp_x\bigl(\varepsilon(\nabla^\Sigma u+y)\bigr),
\]
as in the Riemannian approach of Brendle \cite{BrendleRiem}. We construct a smooth local function touching the regularized convex envelope from above at a contact point. A Jacobi field calculation shows that the product of its Hessian determinant and the Jacobian determinant of $\Phi_\varepsilon$ converges to $\det B_y$ as $\varepsilon\to 0$. This allows us to transfer the lower bound for the Monge-Amp\`ere mass to an integral lower bound for $\det B_y$ on the corresponding annular regions of the normal bundle. In codimension two, integration along the normal fibers then gives the sharp constant $n\omega_n^{1/n}$, as in Brendle's Euclidean argument. In codimension four, following Han-Xu \cite{HanXu}, we compare the masses on adjacent annuli in the squared slope variable. A lower bound for their difference follows from the convexity of the difference between the Monge-Amp\`ere mass of the sublevel sets of the gradient norm and its Euclidean lower bound. On the other hand, the convexity of the contact set in each normal fiber and the concavity of the $n$-th root of $\det B_y$ allow us to apply the estimate of Han-Xu \cite[Lemma 3.4]{HanXu} and obtain the corresponding upper bound. We also present the direct proof in codimension two to make explicit how the annular mass bound yields the sharp constant by integration over annuli in the two-dimensional normal spaces, without the comparison of successive increments needed in codimension four. The result in all lower codimensions follows from the case $m=4$ by totally geodesic inclusion.

The paper is organized as follows. In Section \ref{sec:flux} we establish the identities for the Hessian cofactor field and the Monge-Amp\`ere mass estimate. Section \ref{sec:envelope} is devoted to the construction and regularity of the convex envelopes and to the localization of their Monge-Amp\`ere mass.
In Section \ref{sec:normal} we establish the ABP estimate and prove Theorem \ref{thm:compact} in codimensions two and four. Finally, in Section \ref{sec:consequences} we complete the proof of the main results and establish the optimality of the constants.

\subsection*{Added note}
In a very recent preprint, which appeared while we were
completing the revision of the present manuscript,
Ghomi and Stavroulakis \cite{GhomiStavABP} developed
a different approach to the ABP method in
Cartan-Hadamard manifolds, based on the integration
of Thom forms over subgradient graphs of suitable
convex envelopes.
Their approach yields new results on the total
curvature conjecture and sharp ABP estimates in
several classes of Cartan-Hadamard manifolds.
Our argument, instead, uses the ordinary Hessian
determinant and relies on a flux comparison to
control the Monge-Amp\`ere mass on annular regions
defined by the norm of the gradient. This finer
control of the Monge-Amp\`ere mass is crucial
to obtaining the sharp Michael-Simon inequality
in codimension up to four.

\subsection*{AI Disclosure}
The authors used ChatGPT (OpenAI) as a supporting tool to explore possible approaches, discuss mathematical
arguments, and revise the exposition. The authors have independently verified all mathematical arguments and take full responsibility for the content of the manuscript.

\subsection*{Acknowledgments}
The authors would like to thank J. Serra for kindly sharing with them the unpublished manuscript \cite{ST}.

\section{Hyperbolic Hessian flux}\label{sec:flux}
\subsection{Identities and convex approximation}
We will use the hyperboloid model of hyperbolic space to construct suitable convex functions and to describe explicitly the isometries used in the approximation and regularity arguments. 
\smallskip

Let $\RR^{d,1}$ be the Minkowski $(d+1)$ dimensional space endowed with the Lorentzian metric  
\[
\iL{y}{z}=\sum_{i=1}^d y_i z_i-y_{d+1}z_{d+1}.
\]
We use the hyperboloid model
\[
\HH^d=\{y\in\RR^{d,1}:\iL{y}{y}=-1,\ y_{d+1}>0\}.
\]
The induced metric on $\HH^d$ is Riemannian, and a simple computation shows that the tangent space to $\HH^d$ at a point $x$ is given by
\[
T_x\HH^d=\{U\in\RR^{d,1}:\iL{U}{x}=0\}.
\]
Thus the position vector $x$ is a unit timelike normal
to the hyperboloid. Let $D$ denote the flat connection
of $\RR^{d,1}$, and let $U,W$ be tangent vector fields
on $\HH^d$. Differentiating $\iL{W}{x}=0$ along $U$
and using $D_Ux=U$, we obtain
\[
\iL{D_UW}{x}=-\iL{U}{W}=-\ip{U}{W}.
\]
Since the Levi-Civita connection $\overline\nabla$
of $\HH^d$ is the tangential projection of $D$,
and since $\iL{x}{x}=-1$, the normal component
of $D_UW$ is $\ip{U}{W}x$. Consequently,
\begin{equation}\label{eq:gauss}
D_UW=\overline\nabla_UW+\ip{U}{W}x.
\end{equation}
In particular, for any fixed $a\in\mathbb{R}^{d,1}$, the restriction of
$L_a(x)=-\iL{x}{a}$ satisfies $\Hess L_a=L_a g$.
For a point $p\in\HH^d$, $L_p=\cosh r$, where $r=d(p,x)$.
The geodesic formula
\[
 \exp_p(r\theta)=\cosh r\,p+\sinh r\,\theta,
 \qquad \theta\in T_p\HH^d,\quad |\theta|=1,
\]
is one-to-one and onto after identifying all directions at $r=0$.
It gives global normal coordinates and, by differentiation,
$g=\dd r^2+\sinh^2r\,g_{S^{d-1}}$. Thus no cut-locus issue arises.

Two consequences will be used. First,
\begin{equation}\label{eq:strictifier}
 \psi_p=\log\cosh r,\qquad
 \Hess\psi_p=g-\dd\psi_p\otimes\dd\psi_p>0,
 \quad |\nabla\psi_p|=\tanh r<1,
 \quad \psi_p=r+O(1).
\end{equation}
Moreover $\psi_{p}, d\psi_{p}, \Hess\psi_{p}$ extend smoothly across $p$ because $L_p>0$ is smooth.
Second, for a future null vector $\ell$, $L_\ell>0$ and
$\nabla L_\ell=-\ell+L_\ell x$, so $|\nabla L_\ell|=L_\ell$.
Consequently
\begin{equation}\label{eq:busemann}
 b_\ell=\log L_\ell,\qquad
 |\nabla b_\ell|=1,\qquad
 \Hess b_\ell=g-\dd b_\ell\otimes\dd b_\ell\ge0.
\end{equation}
For $x=\exp_p(r\theta)$ choose $\ell=p-\theta$; then
$b_\ell(p)=0$ and $b_\ell(x)=r$.

The functions to which we apply the mass estimate below will be
$C^{1,1}_{\mathrm{loc}}$ convex envelopes. We need smooth approximation
in $W^{2,d}_{\mathrm{loc}}$ as well as in $C^1_{\mathrm{loc}}$, so that
their Hessian determinants converge in $L^1_{\mathrm{loc}}$.
Convex smoothing in a general Riemannian setting is developed in
\cite{GreeneWu}. In hyperbolic space, averaging over isometries gives
the stronger convergence needed here directly.

\begin{lemma}[Strong smooth convex approximation]\label{lem:smoothing}
Let $f\in C^{1,1}_{\mathrm{loc}}(\HH^d)$ be geodesically convex and
suppose $|f(x)-d(p,x)|\le C$ on $\HH^d$. There are smooth functions
$f_j$ such that
\[
 \Hess f_j>0,\qquad |\nabla f_j|<1,\qquad
 f_j\longrightarrow f\quad\text{in }C^1_{\mathrm{loc}}
                         \text{ and }W^{2,d}_{\mathrm{loc}},
\]
and $|f_j(x)-d(p,x)|\le C_0$ for one constant $C_0$ independent of $j$.
\end{lemma}
\begin{proof}
First, $f$ is one-Lipschitz. If $Z\in T_x\HH^d$ is a unit vector,
convexity along its complete geodesic gives
\[
 df_x(Z)\le\frac{f(\exp_x(RZ))-f(x)}R
 \le 1+\frac{d(p,x)+C-f(x)}R.
\]
Let $R\to\infty$ and replace $Z$ by $-Z$.

Let $G=SO_0(d,1)$ act on the hyperboloid, and choose nonnegative
$\rho_j\in C_c^\infty(G)$ of integral one, with respect to left
Haar measure, whose supports shrink to the identity. Set
\[
 v_j(x)=\int_G\rho_j(g)f(g^{-1}x)\,\dd g.
\]
Each $v_j$ is convex and one-Lipschitz because isometries preserve
geodesics and distances. To verify smoothness, choose locally a
smooth family $h_x\in G$ with $h_{x}p=x$. Such a family exists by the rank theorem, since $G$ acts transitively on $\HH^d$.
The substitution $g=h_xk$ uses only left invariance of Haar measure
and yields
\[
 v_j(x)=\int_G\rho_j(h_xk)f(k^{-1}p)\,\dd k.
\]
On a relatively compact neighborhood of $x$, the integrand has support in a fixed compact subset of $G$, on which $f(k^{-1}p)$ is bounded. Since only the smooth factor
$\rho_j(h_xk)$ depends on $x$, we can differentiate under the integral sign at every order, obtaining that $v_j$ is smooth.

As $g$ tends to the identity in $G$, the corresponding isometries converge smoothly to the identity on compact subsets of $\HH^d$. Consequently, the functions $f\circ g^{-1}$ converge to $f$ in $C^1_{\mathrm{loc}}$ and $W^{2,d}_{\mathrm{loc}}$. To see this, fix relatively compact
coordinate neighborhoods $K\Subset U$ and note that $g^{-1}(K)\subset U$ for $g$ sufficiently close to the identity. The chain rule and the uniform bounds on the first and second derivatives of the isometries give
\[
 \|f\circ g^{-1}\|_{W^{2,d}(K)}
 \le C\|f\|_{W^{2,d}(U)},
\]
with $C$ independent of $g$ near the identity. Approximate $f$ in $W^{2,d}(U)$ by smooth functions. For each such function, composition with $g^{-1}$ gives convergence together with its first two derivatives uniformly on $K$. The above uniform bound and the triangle inequality then yield the convergence of $f\circ g^{-1}$ to $f$ in $W^{2,d}(K)$. The convergence in $C^1(K)$ follows directly from the continuity of $f$ and its first derivatives and the smooth convergence of the isometries to the identity on compact sets. Averaging with respect to $\rho_j(g)\,dg$, we conclude that
$v_j\to f$ in $C^1_{\mathrm{loc}}\cap W^{2,d}_{\mathrm{loc}}$.

For $j\ge2$, put $f_j=(1-j^{-1})v_j+j^{-1}\psi_p$.
Equation \eqref{eq:strictifier} gives $\Hess f_j>0$ and
\[
 |\nabla f_j|\le1-j^{-1}+j^{-1}\tanh d(p,x)<1.
\]
Since $\psi_p$ is smooth and $j^{-1}\to0$, we have $f_j\to f$ in $C^1_{\mathrm{loc}}(\HH^d)$ and $W^{2,d}_{\mathrm{loc}}(\HH^d)$. Finally, all supports of
$\rho_j$ lie in one relatively compact neighborhood $V$ of the
identity. Set $D_0=\sup_{g\in V}d(gp,p)$, which is finite by the relative compactness of $V$. Since $g$ is an isometry, the triangle inequality gives
\[
 |d(p,g^{-1}x)-d(p,x)|
 =|d(gp,x)-d(p,x)|\le D_0
\]
for every $g\in V$ and $x\in\HH^d$. Thus $|v_j-d(p,\cdot)|\le C+D_0$ globally. Since
$d(p,x)-\log2\le\psi_p(x)\le d(p,x)$, the same conclusion for $f_j$ holds with $C_0=\max\{C+D_0,\log2\}$.
\end{proof}

\subsection{The Hessian cofactor flux}
We use the cofactor case of Reilly's Newton-operator identities
\cite[Proposition 1]{Reilly} in the normalized-flux
formulation of \cite[Lemmas 4.1--4.4]{GS}. We derive the corresponding divergence formula in hyperbolic space and establish an identity relating the cofactor field
to the Hessian determinant, which will allow us to estimate the Monge-Amp\`ere mass using the coarea formula. The calculation is included to fix signs and normalizations.
We use the convention
\[
 R(U,W)Z=\overline\nabla_U\overline\nabla_W Z
 -\overline\nabla_W\overline\nabla_U Z
 -\overline\nabla_{[U,W]}Z
 =-\big(\ip{W}{Z}U-\ip{U}{Z}W\big).
\]
The metric identifies the Hessian with the self-adjoint endomorphism
$\mathrm{hess}\,f$ determined by
\[
 g((\mathrm{hess}\,f)X,Y)=\Hess f(X,Y),\qquad (\mathrm{hess}\,f)X=\overline\nabla_X\nabla f.
\]
Throughout the paper, determinants and inverses of a Hessian are
understood in this sense.
For $(\mathrm{hess}\,f)>0$, write $\cof(\mathrm{hess}\,f)\doteq(\det(\mathrm{hess}\,f))(\mathrm{hess}\,f)^{-1}$.

\begin{lemma}[Hyperbolic cofactor flux]\label{lem:flux}
Let $d\ge2$, let $f$ be smooth on $\HH^d$ with $\Hess f>0$,
and work where $|\nabla f|>0$. Define
\begin{equation}\label{eq:V}
V_f=|\nabla f|^{-d}\cof(\mathrm{hess}\,f)(\nabla f).
\end{equation}
Then
\begin{equation}\label{eq:fluxdet}
 V_f(|\nabla f|)=|\nabla f|^{1-d}\det(\mathrm{hess}\,f)>0,\qquad \divg V_f>0.
\end{equation}
On a level hypersurface of $f$, with outward normal $\nu=\nabla f/|\nabla f|$
and shape operator $A(W)=\overline\nabla_W\nu$,
\begin{equation}\label{eq:normalflux}
 \ip{V_f}{\nu}=\det A.
\end{equation}
\end{lemma}
\begin{proof}
Choose an orthonormal frame $\{e_i\}$ that is geodesic at
$x\in\HH^d$. Write $f_{ij}=\Hess f(e_i,e_j)$ and let $(f^{ij})$
be the matrix of $(\mathrm{hess}\,f)^{-1}$. Then, at $x$,
\begin{equation}\label{eq:commutator}
 \nabla_k f_{ij}-\nabla_i f_{kj}
 =\ip{R(e_k,e_i)\nabla f}{e_j}
 =f_k\delta_{ij}-f_i\delta_{kj}.
\end{equation}
Differentiating $\cof(\mathrm{hess}\,f)$ and relabelling summed indices yields
\begin{align}
 \big(\divg\cof(\mathrm{hess}\,f)\big)_j
 &=\det(\mathrm{hess}\,f)\,\big(f^{ij}f^{ab}\nabla_i f_{ab}
                  -f^{ia}f^{bj}\nabla_i f_{ab}\big)\notag\\
 &=\det(\mathrm{hess}\,f)\,f^{bj}f^{ia}
       (\nabla_b f_{ia}-\nabla_i f_{ba})\notag\\
 &=\det(\mathrm{hess}\,f)\,\big[(\tr (\mathrm{hess}\,f)^{-1})
       (\mathrm{hess}\,f)^{-1}-(\mathrm{hess}\,f)^{-2}\big]_{jk}f_k.
 \label{eq:divcof}
\end{align}
Since $\nabla |\nabla f|=(\mathrm{hess}\,f)\nabla f/|\nabla f|$ and
$\cof(\mathrm{hess}\,f)(\mathrm{hess}\,f)=\det(\mathrm{hess}\,f)I$, it follows that
\[
 \begin{aligned}
 V_f(|\nabla f|)&=|\nabla f|^{-d-1}
       \ip{\cof(\mathrm{hess}\,f)(\nabla f)}{(\mathrm{hess}\,f)\nabla f}\\
 &=|\nabla f|^{1-d}\det(\mathrm{hess}\,f).
 \end{aligned}
\]
Leibniz' rule then gives
\begin{align*}
 \divg V_f
 &=|\nabla f|^{-d}\ip{\divg\cof(\mathrm{hess}\,f)}{\nabla f}\\
 &\quad+d|\nabla f|^{-d}\det(\mathrm{hess}\,f)\\
 &\quad-d|\nabla f|^{-d-1}
       \ip{\nabla |\nabla f|}{\cof(\mathrm{hess}\,f)(\nabla f)}\\
 &=|\nabla f|^{-d}\ip{\divg\cof(\mathrm{hess}\,f)}{\nabla f}.
\end{align*}
Let us now diagonalize $\mathrm{hess}\,f$ and let us denote by $\lambda_1,\ldots,\lambda_d$ its (positive) eigenvalues.
Equation \eqref{eq:divcof} becomes
\begin{equation}\label{eq:divpositive}
 \divg V_f=\frac{\det(\mathrm{hess}\,f)}{|\nabla f|^d}
 \sum_{i=1}^d\frac{f_i^2}{\lambda_i}
                 \sum_{j\ne i}\frac1{\lambda_j}>0.
\end{equation}
The strict sign uses $d\ge2$ and $\nabla f\ne0$.
Finally, choose an orthonormal frame $e_1,\ldots,e_{d-1},e_d=\nu$ adapted to a level set of $f$. For tangent vectors $X,Y$,
\[
 \Hess f(X,Y)=\ip{\overline\nabla_X(|\nabla f|\nu)}{Y}
 =|\nabla f|\ip{A X}{Y}.
\]
The $dd$ entry of $\cof(\mathrm{hess}\,f)$ is the determinant of
this tangential block. Consequently
\[
 \ip{V_f}{\nu}
 =|\nabla f|^{1-d}\det\big[\Hess f(e_a,e_b)\big]_{a,b=1}^{d-1}
 =|\nabla f|^{1-d}|\nabla f|^{d-1}\det A=\det A.
\]
\end{proof}

The following proposition compares the flux through a small level hypersurface of $f$ with the flux through $\left\{|\nabla f|=\rho\right\}$.

\begin{proposition}[Annular Monge--Amp\`ere mass]\label{prop:annular}
Let $f\in C^\infty(\HH^d)$, $d\ge2$, satisfy $\Hess f>0$ and
$f(x)=d(p,x)+O(1)$ for some $p\in\HH^d$. For $0<s<t<1$,
\begin{equation}\label{eq:annular}
 \int_{\{s<|\nabla f|<t\}}\det(\mathrm{hess}\,f)\dV
 \ge\omega_d(t^d-s^d).
\end{equation}
\end{proposition}
\begin{proof}
We first show that $|\nabla f|<1$ everywhere. Fix $x\in\HH^d$ and let $Z$ be a unit vector in $T_x\HH^d$. Properness and strict convexity of $f$ imply the existence of a unique point of minimum $q$ for $f$. Let $C>0$ be a real constant such that $|f(y)-d(p,y)|\leq C$ for all $y\in\HH^d$. Convexity on a complete geodesic starting at $x$ gives
\begin{align*}
 df_x(Z)&\le\frac{f(\exp_x(tZ))-f(x)}{t}\\
 &\leq \frac{d(\exp_x(tZ),p)+C-f(x)}{t}\\
 &\leq \frac{t+d(p,x)+C-f(x)}{t}\\
 &\leq 1+\frac{2C}{t}.
\end{align*}
Letting $t\to\infty$, replacing $Z$ by $-Z$ and using the linearity of $df_x$ proves $|\nabla f|\le1$.
If $|\nabla f|=1$ at some point, strict positivity of the Hessian along the
geodesic in direction $\nabla f$ would give a directional derivative greater than one.
Thus $|\nabla f|<1$ everywhere. The growth estimate also holds
with $p$ replaced by $q$, after changing the constant.
For a fixed constant $C'>0$, radial convexity with $r=d(q,x)>0$
therefore gives
\begin{equation}\label{eq:secant}
 |\nabla f|(x)\geq\partial_r f(x)
 \geq\frac{f(x)-f(q)}r\ge1-\frac{C'}r.
\end{equation}
Hence $|\nabla f|\to1$ uniformly at infinity. Away from $q$,
$\nabla |\nabla f|=(\mathrm{hess}\,f)\nabla f/|\nabla f|\neq0$. Consequently every $\{|\nabla f|=\rho\}$,
$0<\rho<1$, is a compact smooth hypersurface, bounding $\{|\nabla f|<\rho\}$.

Now fix $\rho\in(0,1)$ and choose $c$ close enough to $f(q)$, so that $\{f\le c\}\subset\{|\nabla f|<\rho\}$. The hypersurface $\Gamma_c=\partial \{f\leq c\}$ is smooth and strictly convex. If we denote by $A_c$ its shape operator, then by \cite[Corollary 5.2]{GS}, we have
\[
\int_{\Gamma_c}\det A_c\dA\geq d\omega_d.
\]
Apply the divergence theorem to
$\{|\nabla f|<\rho\}\setminus\{f\le c\}$ using Lemma \ref{lem:flux}:
\[
 \mathcal F(\rho)\doteq
 \int_{\{|\nabla f|=\rho\}}\frac{V_f(|\nabla f|)}{|\nabla |\nabla f||}\dA
 =\int_{\{f=c\}}\det A_c\dA+\int_{\{|\nabla f|<\rho\}\setminus\{f\le c\}}\divg V_f\dV\geq d\omega_d.
\]
Note that no convexity of $\{|\nabla f|<\rho\}$ is needed in this comparison. Finally, the coarea formula and
\eqref{eq:fluxdet} give
\[
 \int_{\{s<|\nabla f|<t\}}\det(\mathrm{hess}\,f)\dV
 =\int_s^t\rho^{d-1}\mathcal F(\rho)\,\dd\rho
 \ge d\omega_d\int_s^t\rho^{d-1}\,\dd\rho.
\]
This proves \eqref{eq:annular}.
\end{proof}

\begin{remark}[The geometric meaning of the flux]\label{rem:geometric-flux}
For a compact regular level set $\Gamma_c=\{f=c\}$, orient the normal
$\nu=\nabla f/|\nabla f|$ toward increasing values of $f$, and let
$\kappa_1,\ldots,\kappa_{d-1}$ be the eigenvalues of
$A_c(X)=\overline\nabla_X\nu$. Equation \eqref{eq:normalflux} says that
\[
 \ip{V_f}{\nu}=\kappa_1\cdots\kappa_{d-1},\qquad
 \int_{\Gamma_c}\ip{V_f}{\nu}\dA
 =\int_{\Gamma_c}\kappa_1\cdots\kappa_{d-1}\dA
\doteq\mathcal G(\Gamma_c).
\]
Thus the normal component of $V_f$ is the Gauss--Kronecker curvature,
and its flux is the total Gauss--Kronecker curvature. The field itself
need not be normal to $\Gamma_c$. For a compact slab
$\{a\le f\le b\}$ containing no critical point, the divergence theorem
gives
\[
 \mathcal G(\Gamma_b)-\mathcal G(\Gamma_a)
 =\int_{\{a<f<b\}}\divg V_f\dV.
\]
This is the level-set comparison of \cite[Lemma 4.3]{GS}; its
space-form version is \cite[Corollary 5.2]{GS}.

Proposition \ref{prop:annular} uses this same field with a different
outer boundary. On $\{|\nabla f|=\rho\}$ the outward normal is
$\nabla(|\nabla f|)/|\nabla(|\nabla f|)|$, and the relevant identity is
\[
 \ip{V_f}{\frac{\nabla(|\nabla f|)}{|\nabla(|\nabla f|)|}}
 =\frac{\rho^{1-d}\det(\mathrm{hess}\,f)}{|\nabla(|\nabla f|)|}.
\]
This flux is not being identified with the total curvature of the
level set of the gradient norm. The total-curvature bound on a small level of $f$ fixes the
normalization, positive divergence compares the two boundaries, and coarea
converts the resulting bound into mass on each annular region. This is
the form of the geometric comparison used by the normal-bundle ABP
argument.
\end{remark}

\subsection{Mass estimates for \texorpdfstring{$C^{1,1}$}{C1,1} functions}
For a $C^{1,1}_{\mathrm{loc}}$ function $f$, the Riemannian Hessian exists almost everywhere and belongs to $L^\infty_{\mathrm{loc}}$. Convexity
makes it nonnegative. We use its determinant as an ordinary
nonnegative density with respect to ambient volume.

\begin{proposition}[$C^{1,1}$ annular mass]\label{prop:c11-mass}
Let $f\in C^{1,1}_{\mathrm{loc}}(\HH^d)$ be geodesically convex,
$d\ge2$, and suppose that $|f(x)-d(p,x)|\le C$ for some $p\in\HH^d$ and $C>0$. Then, for $0<s<t<1$,
\begin{equation}\label{eq:c11-annular}
 \int_{\{s<|\nabla f|<t\}}\det(\mathrm{hess}\,f)\dV
 \ge\omega_d(t^d-s^d).
\end{equation}
Consequently, for every nonnegative $a\in C_c((0,1))$,
\begin{equation}\label{eq:c11-weighted}
 \int_{\HH^d}a(|\nabla f|)\det(\mathrm{hess}\,f)\dV
 \ge d\omega_d\int_0^1a(r)r^{d-1}\,\dd r,
\end{equation}
and $\int_{\HH^d}\det(\mathrm{hess}\,f)\dV\ge\omega_d$.
More precisely, if
\[
\displaystyle
 M_f(t)=\int_{\{|\nabla f|<t\}}
 \det(\mathrm{hess}\,f)\dV,\qquad 0<t<1,
\]
then the function
\[
t\mapsto M_f(\sqrt{t})-\omega_dt^{d/2}
\]
is nondecreasing and convex on $(0,1)$.
\end{proposition}
\begin{proof}
By Lemma \ref{lem:smoothing}, we have
\[
|\nabla f_j|\to |\nabla f|\quad\text{locally uniformly},\qquad
 \det(\mathrm{hess}\,f_j)\to \det(\mathrm{hess}\,f)\quad\text{in }L^1_{\mathrm{loc}}.
\]
For the latter, in an orthonormal frame use
$|\det A-\det B|\le C_d|A-B|(|A|+|B|)^{d-1}$
and H\"older's inequality.

Increase the uniform growth constant $C_0$ to include $f$.
Radial convexity, with $r=d(p,x)>0$, gives
\[
|\nabla f_j|(x)\ge\partial_r f_j(x)
 \ge\frac{f_j(x)-f_j(p)}r\ge1-\frac{2C_0}r.
\]
The same inequality holds for $|\nabla f|$. Thus, for every fixed $t<1$,
all sets $\{|\nabla f_j|\le t\}$ and $\{|\nabla f|\le t\}$ lie in the compact ball
$K_t=\overline B(p,1+2C_0/(1-t))$.

Since $|\nabla f|$ is locally Lipschitz, almost every point $x$ of this level set is both a point of differentiability of $|\nabla f|$ and a point of density one of the level set. If $d|\nabla f|(x)\ne0$, differentiability implies that, in local coordinates around $x$, there is an open cone of directions along which $|\nabla f|$ is strictly greater than $b$ sufficiently close to $x$. Since this cone occupies a fixed positive proportion of every sufficiently small coordinate ball centered at $x$, this contradicts the density one property. Hence $d|\nabla f|=0$ almost everywhere on $\{|\nabla f|=b\}$. On the other hand, at almost every point where $|\nabla f|>0$, the chain rule gives
\[
 \nabla|\nabla f|
 =\frac{(\mathrm{hess}\,f)\nabla f}{|\nabla f|}.
\]
Thus, almost everywhere on $\{|\nabla f|=b\}$, the nonzero vector $\nabla f$ lies in the kernel of $\mathrm{hess}\,f$, proving the claim.

Let $A_j=\{s<|\nabla f_j|<t\}$ and $A=\{s<|\nabla f|<t\}$. Then
\begin{align*}
 \left|\int_{A_j}\det(\mathrm{hess}\,f_j)\dV-\int_A \det(\mathrm{hess}\,f)\dV\right|
 \le&\int_{K_t}|\det(\mathrm{hess}\,f_j)-\det(\mathrm{hess}\,f)|\dV
   \\&+\int_{K_t}\det(\mathrm{hess}\,f)\,|\chi_{A_j}-\chi_A|\dV.
\end{align*}
The first term tends to zero. In the second, the characteristic functions
converge wherever $|\nabla f|\notin\{s,t\}$; on those two levels $\det(\mathrm{hess}\,f)=0$
almost everywhere. The dominated convergence theorem applies, since the
integrand is bounded by the integrable function $\det(\mathrm{hess}\,f)$ on $K_t$. Proposition \ref{prop:annular} now gives
\eqref{eq:c11-annular}.

To obtain \eqref{eq:c11-weighted}, partition a compact interval
containing $\spt a$ and apply \eqref{eq:c11-annular} on each open
subinterval, multiplied by the infimum of $a$ there. Their sum is
bounded above by the left side of \eqref{eq:c11-weighted}.
Letting the maximum length of the subintervals tend to zero,
we obtain the desired inequality. Finally, let $s\downarrow0$
and $t\uparrow1$ in \eqref{eq:c11-annular} and use monotone
convergence and $\det(\mathrm{hess}\,f)\ge0$.

For the last assertion, denote by $F_j$ the flux
in the proof of Proposition \ref{prop:annular} for $f_j$.
The divergence theorem between two levels of $|\nabla f_j|$
shows that $F_j$ is nondecreasing. By coarea,
\[
\displaystyle
 M_{f_j}(t)=\int_0^t r^{d-1}F_j(r)\,dr.
\]
Consequently,
\[
\displaystyle
 \frac{d}{dt}\left[M_{f_j}(\sqrt{t})-\omega_dt^{d/2}\right]
 =\frac12t^{(d-2)/2}
 \left[F_j(\sqrt{t})-d\omega_d\right].
\]
Both factors on the right are nonnegative and
nondecreasing. The preceding compactness and determinant
convergence apply equally to the sets $\{|\nabla f_j|<t\}$,
since the limiting determinant vanishes almost everywhere
on $\{|\nabla f|=t\}$. Thus $M_{f_j}(t)\to M_f(t)$ for every
$0<t<1$. The claimed monotonicity and convexity are therefore
preserved in the limit.
\end{proof}

\section{Convex envelopes and their regularity}\label{sec:envelope}
The envelope of geodesically convex one-Lipschitz functions lying below a given function on a submanifold need not be differentiable.
We regularize its defining constraint and use hyperbolic isometries
to prove $C^{1,1}_{\mathrm{loc}}$ regularity of the resulting envelopes. This
allows the annular estimate to be used before taking the limit
on the normal bundle.

\subsection{The convex envelope and its contact set}
Let $F:\Sigma\to\HH^d$ be a smooth immersion of a compact manifold
with possibly empty smooth boundary, and let $u\in C^2(\Sigma)$.
When the boundary is nonempty, suppose that
$\partial_\eta u=1$, where $\eta$ is the outward unit conormal.
Set
\begin{equation}\label{eq:envelope}
 w(z)=\sup\{\varphi(z):\varphi\text{ geodesically convex on }\HH^d,
       \ \Lip(\varphi)\le1,\quad \varphi\circ F\le u\},
\end{equation}
and write
\[
 C_u=\{x\in\Sigma:w(F(x))=u(x)\},\qquad
 \Gamma_u=C_u\cap\operatorname{int}\Sigma.
\]
To check that this definition gives a finite distance-like function,
fix $p\in\HH^d$ and put $R=\max_\Sigma d(p,F(x))$ and
$u_-=\min_\Sigma u$. For each $z$, the Busemann functions in
\eqref{eq:busemann} provide a convex one-Lipschitz function $b$
with $b(p)=0$ and $b(z)=d(p,z)$. Then $b+u_--R$ is admissible.
Conversely, fixing $x_0\in\Sigma$, every admissible function satisfies
\[
 \varphi(z)\le u(x_0)+d(z,F(x_0))
 \le d(p,z)+u(x_0)+d(p,F(x_0)).
\]
It follows that $w$ is finite, geodesically convex, one-Lipschitz,
and
\begin{equation}\label{eq:envelope-growth}
 |w(z)-d(p,z)|\le C
\end{equation}
for some $C$. Indeed, the supremum preserves the convexity inequality
and the common Lipschitz bound. Also $w\circ F\le u$, so $w$ itself
is admissible and $C_u$ is compact.

\subsection{A criterion for $C^{1,1}$ regularity}
We first record a consequence of the symmetries of
hyperbolic space. For $z\in\HH^d$ and a unit $Z\in T_z\HH^d$, define the linear map
\[
 A_{z,Z}q=\iL{q}{Z}z-\iL{q}{z}Z.
\]
Since $A_{z,Z}$ is skew-symmetric with respect to the Lorentzian inner product, $g_h^{z,Z}=\exp(hA_{z,Z})$ is a one-parameter group of hyperbolic isometries. Moreover, since $A_{z,Z}z=Z$ and $A_{z,Z}Z=z$, we have
\begin{equation}\label{eq:transvection}
 g_h^{z,Z}z=\cosh h\,z+\sinh h\,Z=\exp_z(hZ).
\end{equation}
The matrices $A_{z,Z}$ depend smoothly on $(z,Z)$. For $z$ in
a compact set and $|Z|=1$, their generating Killing fields and
their derivatives are uniformly bounded on any other fixed
compact set, as are their flows for bounded sufficiently small $h$.

\begin{lemma}\label{lem:isometric-regularity}
Let $q$ be geodesically convex and one-Lipschitz on $\HH^d$.
Suppose that for every compact $K$ there are $B_K,h_K>0$ such that
\begin{equation}\label{eq:isometric-second-difference}
 q(g_h^{z,Z}z)+q(g_{-h}^{z,Z}z)-2q(z)\le B_Kh^2
\end{equation}
for $z\in K$, $|Z|=1$, and $|h|<h_K$. Then
$q\in C^{1,1}_{\mathrm{loc}}(\HH^d)$.
\end{lemma}
\begin{proof}
Equation \eqref{eq:transvection} identifies the left side with
the symmetric second difference along a geodesic. Its lower
bound is zero by convexity. In a relatively compact coordinate
chart, the coordinate points $x\pm h\xi$ differ from
$\exp_x(\pm hZ)$ by $O(h^2|\xi|^2)$, where $Z$ has components
$\xi$. This follows from the second-order Taylor expansion of
the geodesic equation and the fact that its coefficients are bounded on a larger compact chart. By Lipschitz continuity, the same estimate holds for the corresponding values of $q$. Applying the estimate to $Z/|Z|_g$ with $h$ replaced by $h|Z|_g$, and using the uniform equivalence of the Riemannian and Euclidean norms on compact subsets of the chart, we obtain
\[
 -C|h\xi|^2\le q(x+h\xi)+q(x-h\xi)-2q(x)
 \le C|h\xi|^2
\]
on smaller charts, for sufficiently small $|h\xi|$. Let $q_\delta$ be the regularization of $q$ by convolution with a standard mollifier in local coordinates. Since the above inequalities are preserved by convolution, dividing by $h^2$ and letting $h\to 0$ shows that the Euclidean Hessians of $q_\delta$ are bounded between $-CI$ and $CI$, while their gradients are uniformly bounded by the local Lipschitz continuity of $q$. Hence, on smaller compact subsets, the Arzelà--Ascoli theorem ensures that a subsequence of the gradients converges uniformly to a Lipschitz vector field. Since $q_\delta$ converges locally uniformly to $q$, we conclude that $q$ is $C^{1,1}_{\mathrm{loc}}$.
\end{proof}

\subsection{Regularized convex envelopes}
The original envelope may fail to be differentiable in the normal directions. To construct more regular convex envelopes, we first associate with $u$ a family of functions defined on the whole ambient space. Consider
\begin{equation}\label{eq:penalty}
 \chi_\varepsilon(r)=
 \begin{cases}
 r^2/(2\varepsilon),&0\le r\le\varepsilon,\\
 r-\varepsilon/2,&r\ge\varepsilon
 \end{cases}
 \qquad(0<\varepsilon\le1)
\end{equation}
and define
\begin{align}
 U_\varepsilon(z)
 &=\min_{x\in\Sigma}\{u(x)+\chi_\varepsilon(d(z,F(x)))\},
       \label{eq:regularized-data}\\
 w_\varepsilon(z)
 &=\sup\{\varphi(z):\varphi\text{ geodesically convex on }\HH^d,
       \ \Lip(\varphi)\le1,\ \varphi\le U_\varepsilon\}.
       \label{eq:regularized-envelope}
\end{align}
As we will see in the proof of Lemma \ref{lem:epsilon-coverage}, if $w_\varepsilon(z)=U_\varepsilon(z)$ and
$|\nabla w_\varepsilon(z)|<1$, then every minimizer $x$ in \eqref{eq:regularized-data} satisfies
$d(z,F(x))<\varepsilon$. Thus, at these points,
\[
 U_\varepsilon(z)
 =u(x)+\frac{d(z,F(x))^2}{2\varepsilon}.
\]
This quadratic expression will allow us to recover the ABP map from the first-order conditions at a minimizer. The linear growth of $\chi_\varepsilon$ preserves the one-Lipschitz bound and gives a uniform comparison between $w_\varepsilon$ and $w$. 
\smallskip

We first establish the regularity of $w_\varepsilon$ needed to apply the annular mass estimate.
\begin{lemma}[Regularity of the regularized envelopes]
\label{lem:regularized-envelope}
The functions $w_\varepsilon$ are finite, geodesically convex,
one-Lipschitz, $C^{1,1}_{\mathrm{loc}}$ and they satisfy
\begin{equation}\label{eq:uniform-envelope-approximation}
 w-\varepsilon/2\le w_\varepsilon\le w.
\end{equation}
In particular, $w_\varepsilon$ converges uniformly to $w$ as $\varepsilon\to 0$ and satisfies the growth estimate \eqref{eq:envelope-growth} with a constant independent of $\varepsilon$.
\end{lemma}
\begin{proof}
Since $\chi_\varepsilon$ and the distance functions $d(\cdot,F(x))$ are one-Lipschitz, so is $U_\varepsilon$. From $r-\varepsilon/2\le\chi_\varepsilon(r)\le r$ and $w(z)\le u(x)+d(z,F(x))$ we get
$w-\varepsilon/2\le U_\varepsilon$. Thus $w-\varepsilon/2$ is admissible in
\eqref{eq:regularized-envelope}. Conversely, since $U_\varepsilon(F(x))\le u(x)$, every admissible function for $w_\varepsilon$ is also
admissible for $w$. This proves \eqref{eq:uniform-envelope-approximation},
from which finiteness and the growth estimate follow. Moreover, by  construction, $w_\varepsilon$ is geodesically convex, one-Lipschitz and satisfies $w_\varepsilon\le U_\varepsilon$.

For a fixed $z$, the function $p\mapsto\chi_\varepsilon(d(z,p))$ is $C^{1,1}$, also at $p=z$ and at $d(z,p)=\varepsilon$. Indeed, it is smooth near $z$, where it coincides with $d(z,p)^2/(2\varepsilon)$, and the two expressions defining $\chi_\varepsilon$ agree together with their first derivatives at $r=\varepsilon$. Writing $r=d(z,p)$ and using the Hessian formula for the distance function in hyperbolic space, we obtain, almost everywhere away from $z$,
\[
 \Hess_p\chi_\varepsilon(r)
 =\chi_\varepsilon''(r)\,\dd r\otimes\dd r
   +\chi_\varepsilon'(r)\coth r\,
                  (g-\dd r\otimes\dd r).
\]
Since $r\coth r$ is increasing and $1/\varepsilon\le\coth\varepsilon$,
\begin{equation}\label{eq:penalty-hessian}
 0\le\Hess_p\chi_\varepsilon(d(z,p))
       \le\coth\varepsilon\,g,\qquad
 |\nabla_p\chi_\varepsilon(d(z,p))|\le1.
\end{equation}
These estimates are uniform in $z$.

Fix a compact set $K$ and consider the one-parameter families of isometries $g_h=g_h^{z_0,Z}$ with $z_0\in K$ and $|Z|=1$.
For $x\in\Sigma$ the curves $p(h)=g_hF(x)$ lie in a fixed compact
set for small $|h|$, and their velocities and accelerations are uniformly bounded. By \eqref{eq:penalty-hessian}, the second derivative of
$h\mapsto\chi_\varepsilon(d(z,p(h)))$ is bounded above by a constant $B_{\varepsilon,K}$ independent of $x,z,z_0,Z$ whenever $d(z,p(h))\ne\varepsilon$. The same bound holds almost everywhere on the set
where $d(z,p(h))=\varepsilon$, since the composition is constant on this set and its second derivative vanishes almost everywhere there.
Since the first derivative is locally Lipschitz, we can integrate this bound.

Let $x$ be a minimizer in \eqref{eq:regularized-data} at $z$. Using the invariance of the distance under isometries and the preceding estimate, we obtain
\begin{align*}
 U_\varepsilon(g_hz)+U_\varepsilon(g_{-h}z)
 &\le 2u(x)+\chi_\varepsilon(d(z,g_{-h}F(x)))
                  +\chi_\varepsilon(d(z,g_hF(x)))\\
 &\le 2U_\varepsilon(z)+B_{\varepsilon,K}h^2 .
\end{align*}
It follows that the function
\[
 z\longmapsto
 \tfrac12\{w_\varepsilon(g_hz)+w_\varepsilon(g_{-h}z)\}
       -\tfrac12B_{\varepsilon,K}h^2
\]
is geodesically convex, one-Lipschitz and lies below $U_\varepsilon$ on $\HH^d$. It is therefore admissible in \eqref{eq:regularized-envelope}.
By maximality of $w_\varepsilon$, we obtain \eqref{eq:isometric-second-difference}, and the desired regularity follows from Lemma \ref{lem:isometric-regularity}.
\end{proof}

The above estimates are not uniform as $\varepsilon\downarrow0$. In Section \ref{sec:normal}, we study the limiting Monge-Amp\`ere mass by means
of a change of variables on the normal bundle.

\subsection{Localization at contacts}

For Euclidean convex envelopes, the vanishing of the Hessian determinant outside the contact set follows from the nonlinear obstacle problem formulation of Oberman \cite{Oberman}; see also Oberman--Silvestre
\cite{OS}. The following lemma gives the corresponding Riemannian version for geodesically convex one-Lipschitz envelopes.

\begin{lemma}[Contact localization]\label{lem:contact-localization}
Let $A\subset\HH^d$ be closed and let $U$ be continuous on $A$.
Suppose that
\[
 v(z)=\sup\{\varphi(z):
       \varphi\text{ geodesically convex on }\HH^d,\quad
       \Lip(\varphi)\le1,\quad \varphi\le U\text{ on }A\}
\]
is finite and $C^{1,1}_{\mathrm{loc}}$. Put
$C=\{z\in A:v(z)=U(z)\}$. Then
\[
 \det(\mathrm{hess}\,v)=0
 \quad\text{almost everywhere on }\HH^d\setminus C.
\]
In particular this applies to $w_\varepsilon$ with
$A=\HH^d$ and $U=U_\varepsilon$.
\end{lemma}

\begin{proof}
The supremum preserves geodesic convexity and the common
one-Lipschitz bound, and $v\le U$ on $A$.
Since $v$ is continuous and $A$ is closed, the contact set $C$
is closed.

The gradient of $v$ is locally Lipschitz, hence differentiable
almost everywhere. At such a point $z$, the function $v$ has
a second-order Taylor expansion, and geodesic convexity gives
$\Hess v(z)\ge0$. We prove that this Hessian is singular whenever
$z\notin C$.

First suppose that $|\nabla v(z)|=1$.
Along $\gamma(t)=\exp_z(t\nabla v(z))$, the Lipschitz bound gives
\[
 v(\gamma(t))\le v(z)+t
 \qquad(t>0).
\]
On the other hand, the second-order expansion gives
\[
 v(\gamma(t))
 =v(z)+t+\frac{t^2}{2}
       \Hess v(z)(\nabla v(z),\nabla v(z))+o(t^2).
\]
It follows that
$\Hess v(z)(\nabla v(z),\nabla v(z))\le0$.
Since the Hessian is nonnegative, $\nabla v(z)$ is a nonzero
kernel vector, and its determinant vanishes.

It remains to consider $z\notin C$ with $|\nabla v(z)|<1$.
Suppose, by contradiction, that $\Hess v(z)>0$.
In normal coordinates $\zeta$ centered at $z$, write
\[
 v(\exp_z\zeta)
 =v(z)+\ip{\nabla v(z)}{\zeta}
       +\frac12\Hess v(z)(\zeta,\zeta)+o(|\zeta|^2).
\]
Choose $\delta_0>0$ sufficiently small and define the smooth
function $q$ by
\[
 q(\exp_z\zeta)
 =v(z)+\ip{\nabla v(z)}{\zeta}
       +\frac12\Hess v(z)(\zeta,\zeta)
       -\delta_0|\zeta|^2.
\]
At $z$ its Hessian is positive definite and its gradient has
norm less than one. By continuity and the Taylor expansion,
on a sufficiently small closed geodesic ball $\overline B$
centered at $z$ we have
\[
 q(z)=v(z),\qquad
 q<v\text{ on }\overline B\setminus\{z\},\qquad
 \Hess q>0,\qquad |\nabla q|<1.
\]
We also choose $\overline B$ disjoint from $C$.

Since $v-q$ is positive on $\partial B$, for sufficiently small
$\delta>0$ the function
\[
 \widetilde v=
 \begin{cases}
 \max\{v,q+\delta\},&\text{in }B,\\
 v,&\text{outside }B
 \end{cases}
\]
agrees with $v$ in a collar of $\partial B$.
Inside $B$ it is the maximum of two geodesically convex,
one-Lipschitz functions. It is therefore locally geodesically
convex and locally one-Lipschitz everywhere, including across
$\partial B$. Restriction to geodesics gives global geodesic
convexity; applying the local Lipschitz estimate along a minimizing
geodesic gives the global one-Lipschitz bound.

Finally, if $A\cap\overline B$ is nonempty, continuity and the absence of contact give
\[
 m=\min_{A\cap\overline B}(U-v)>0.
\]
As $q\le v$ on $\overline B$, choosing also $\delta<m$ ensures $\widetilde v\le v+\delta\le U$ on $A\cap\overline B$. Since $\widetilde v=v$ outside $B$, we conclude that $\widetilde v\le U$ on $A$. The same conclusion holds if $A\cap\overline B$ is empty.

Thus $\widetilde v$ is an admissible competitor, but
$\widetilde v(z)=v(z)+\delta>v(z)$, contradicting the definition
of $v$. Hence $\Hess v(z)$ cannot be positive definite.
Its nonnegativity now implies $\det(\mathrm{hess}\,v(z))=0$.

The final assertion follows from
Lemma \ref{lem:regularized-envelope}.
\end{proof}

\section{The normal contact argument}\label{sec:normal}
Let $F:\Sigma^n\to\HH^{n+m}$ be a compact smooth isometric
immersion. As usual, we identify tangent vectors to $\Sigma$ with their
images under the differential of the immersion and write $\exp_x$ for
the ambient exponential map at $F(x)$. Let $u\in C^{2,\alpha}(\Sigma)$, $0<\alpha<1$, satisfy
$\partial_\eta u=1$ when the boundary is nonempty, and let $w$ be
its convex envelope \eqref{eq:envelope}. We write $d=n+m$ and set
\begin{equation}\label{eq:contact}
\begin{gathered}
 v(x,y)=\nabla^\Sigma u(x)+y,\qquad
 \rho(x,y)^2=|\nabla^\Sigma u(x)|^2+|y|^2,\\
 B_y=\Hess^\Sigma u-\ip{II}{y},\\
 \mathcal C=\{(x,y)\in N\Sigma:
           x\in\Gamma_u,\ \rho(x,y)<1,\\ w(q)\ge u(x)+\ip{v(x,y)}{\exp_{F(x)}^{-1}q}\quad\text{for all }q\in\HH^d\}.
\end{gathered}
\end{equation}
Here $N\Sigma$ denotes the rank-$m$ normal bundle of $\Sigma$. Its measure is $\dd y\dV_\Sigma$, where
$\dd y$ is the Euclidean volume in the normal fiber.
The set $\mathcal C$ is relatively closed in $\{(x,y)\in N\Sigma:x\in\operatorname{int}\Sigma,\ \rho(x,y)<1\}$ by continuity. Its fibers $\mathcal C_x$ are convex, since the condition
$\rho(x,y)<1$ defines a convex set in $N_x\Sigma$
and the remaining inequalities are affine in $y$. Moreover $B_y\ge0$ on $\mathcal C$. Indeed, for $a=F(x)$ the function $x'\mapsto u(x')-\ip{v(x,y)}{\exp_a^{-1}F(x')}$ has a minimum at $x$. In ambient normal coordinates at $a$ its Hessian there is $B_y$, by the Gauss formula. 

\subsection{Regularized contacts and the ABP map}
For $0<\varepsilon\le1$ consider the functions $U_\varepsilon$ and $w_\varepsilon$ of Section \ref{sec:envelope}. Define \begin{equation}\label{eq:normal-exp}
\Phi_\varepsilon(x,y)=\exp_x\big(\varepsilon v(x,y)\big),
\end{equation}
and denote by $\tau_\varepsilon$ the parallel transport along $t\mapsto\exp_x(tv(x,y))$, from $t=0$ to $t=\varepsilon$. This is the ABP map used in Brendle's Riemannian approach \cite{BrendleRiem}. However, in our setting, $\varepsilon$ is the parameter used in the construction of regularized convex envelopes, and we study the limit as $\varepsilon\to0$.

The relevant source contacts are
\begin{equation}\label{eq:epsilon-contact}
 E_\varepsilon=
 \left\{(x,y)\in N\Sigma:
 x\in\operatorname{int}\Sigma,\ \rho<1,\quad
 w_\varepsilon(\Phi_\varepsilon(x,y))
       =u(x)+\frac{\varepsilon}{2}\rho^2\right\}.
\end{equation}

\begin{lemma}[Coverage of the regularized contacts]
\label{lem:epsilon-coverage}
If $w_\varepsilon(z)=U_\varepsilon(z)$ and
$|\nabla w_\varepsilon(z)|<1$, then
$z=\Phi_\varepsilon(x,y)$ for some $(x,y)\in E_\varepsilon$.
At every $(x,y)\in E_\varepsilon$,
\begin{equation}\label{eq:contact-gradient}
 \nabla w_\varepsilon(\Phi_\varepsilon(x,y))
       =\tau_\varepsilon v(x,y),\qquad
 |\nabla w_\varepsilon(\Phi_\varepsilon(x,y))|=\rho(x,y).
\end{equation}
\end{lemma}
\begin{proof}
Fix $z\in\HH^d$ such that
\[
w_\varepsilon(z)=U_\varepsilon(z),
\qquad
|\nabla w_\varepsilon(z)|<1.
\]
Choose $x\in\Sigma$ realizing the minimum
in the definition of $U_\varepsilon(z)$, so that
\[
U_\varepsilon(z)
=
u(x)+\chi_\varepsilon(d(z,F(x))).
\]
By the definition of $U_\varepsilon$, the function
\[
z'\longmapsto
u(x)+\chi_\varepsilon(d(z',F(x)))
\]
lies above $w_\varepsilon$ on $\HH^d$,
with equality at $z$. Hence $z$ is a global minimum for the difference of the functions and, since both functions are continuously differentiable,
their gradients agree at $z$. Thus
\[
|\nabla w_\varepsilon(z)|
=
\chi_\varepsilon'(d(z,F(x)))
=
\min\left\{
\frac{d(z,F(x))}{\varepsilon},1
\right\}.
\]
Here the identity is understood also when
$z=F(x)$, where both gradients vanish. Since $|\nabla w_\varepsilon(z)|<1$, it follows that
\[
d(z,F(x))<\varepsilon.
\]
Consequently, 
\[
\chi_\varepsilon(d(z,F(x)))
=
\frac{d(z,F(x))^2}{2\varepsilon}.
\]
Moreover, the definition of $\chi_\varepsilon$ gives
\[
\chi_\varepsilon(r)
\leq\frac{r^2}{2\varepsilon}
\qquad\text{for every }r\geq0.
\]
Hence, for every $q\in\Sigma$,
\[
\begin{aligned}
u(x)+\frac{d(z,F(x))^2}{2\varepsilon}
&=
u(x)+\chi_\varepsilon(d(z,F(x)))\\
&\leq
u(q)+\chi_\varepsilon(d(z,F(q)))\\
&\leq
u(q)+\frac{d(z,F(q))^2}{2\varepsilon}.
\end{aligned}
\]
Therefore $x$ is a global minimizer of
\[
q\longmapsto
\varepsilon u(q)+\frac12d(F(q),z)^2.
\]

We can now proceed as in Brendle's
Riemannian ABP argument, \cite{BrendleRiem}.
Let $\gamma:[0,1]\to\HH^d$
be the minimizing geodesic from $F(x)$ to $z$,
parametrized with constant speed. Then
\[
\gamma(0)=F(x),\qquad
\gamma(1)=z,\qquad
|\dot\gamma(0)|=d(F(x),z)<\varepsilon.
\]
We claim that $x\in\operatorname{int}\Sigma$.
Indeed, if $x\in\partial\Sigma$, the first variation in the inward
conormal direction $-\eta$, using $\partial_\eta u=1$, gives
\[
0\leq -\varepsilon\,\partial_\eta u
+\langle\dot\gamma(0),\eta\rangle
\leq -\varepsilon+|\dot\gamma(0)|<0,
\]
a contradiction.

Since $x$ is an interior minimizer, the geodesic $\gamma$
also minimizes the corresponding energy functional with
variable initial point on $\Sigma$.
Indeed, for every smooth path $\beta:[0,1]\to\HH^d$
with $\beta(0)=F(q)$ for some $q\in\Sigma$ and $\beta(1)=z$,
the length bound and Cauchy--Schwarz give
\[
 d(F(q),z)^2
 \le\left(\int_0^1|\dot\beta(t)|\,dt\right)^2
 \le\int_0^1|\dot\beta(t)|^2\,dt.
\]
Consequently,
\[
\begin{aligned}
 \varepsilon u(q)+\frac12\int_0^1|\dot\beta(t)|^2\,dt
 &\ge \varepsilon u(q)+\frac12d(F(q),z)^2\\
 &\ge \varepsilon u(x)+\frac12d(F(x),z)^2\\
 &=\varepsilon u(x)+\frac12\int_0^1|\dot\gamma(t)|^2\,dt.
\end{aligned}
\]
Thus $(x,\gamma)$ minimizes
\[
 (q,\beta)\longmapsto
 \varepsilon u(q)+\frac12\int_0^1|\dot\beta(t)|^2\,dt
\]
among pairs with $q\in \Sigma$, $\beta(0)=F(q)$ and $\beta(1)=z$. Varying $q$ at $x$ and applying the first variation formula gives
\[
 \dot\gamma(0)-\varepsilon \nabla^\Sigma u(x)
 \in N_x\Sigma.
\]
Therefore there is $y\in N_x\Sigma$ such that
\[
\dot\gamma(0)
=\varepsilon\big(\nabla^\Sigma u(x)+y\big)
=\varepsilon v(x,y).
\]
By uniqueness of the geodesic with these initial data,
\[
z=\Phi_\varepsilon(x,y),\qquad
\rho(x,y)=\frac{|\dot\gamma(0)|}{\varepsilon}=\frac{d(F(x),z)}{\varepsilon}<1.
\]
Consequently, 
\[
w_\varepsilon(z)=U_{\varepsilon}(z)
=u(x)+\frac{\varepsilon}{2}\rho(x,y)^2,
\]
so $(x,y)\in E_\varepsilon$.

Conversely, let $(x,y)\in E_\varepsilon$ and write
$z=\Phi_\varepsilon(x,y)$. Since
$d(z,F(x))=\varepsilon\rho(x,y)<\varepsilon$, we have
\[
w_\varepsilon(z)\leq U_\varepsilon(z)
\leq u(x)+\chi_\varepsilon(d(z,F(x)))
=u(x)+\frac{\varepsilon}{2}\rho(x,y)^2
=w_\varepsilon(z).
\]
Thus $w_\varepsilon$ touches from below the smooth function
\[
z'\longmapsto u(x)+\frac{d(F(x),z')^2}{2\varepsilon}
\]
at $z$. Along the geodesic
$\sigma(t)=\exp_x(tv(x,y))$ for $0\leq t\leq\varepsilon$,
the first variation with respect to the terminal point gives
\[
\nabla w_\varepsilon(z)
=\dot\sigma(\varepsilon)=\tau_\varepsilon v(x,y).
\]
Taking norms gives the second identity in \eqref{eq:contact-gradient}.
\end{proof}
\begin{remark}
We have thus proved that 
\[
\Phi_\varepsilon(E_\varepsilon)=\{z\in\HH^d\,|\, w_\varepsilon(z)=U_\varepsilon(z) \mathrm{\, and\, }
|\nabla w_\varepsilon(z)|<1 \}.
\]
\end{remark}

\subsection{The Monge-Amp\`ere density under the ABP map}
To relate the Monge-Amp\`ere mass of $w_\varepsilon$ to the geometry of $\Sigma$ and to the Hessian of $u$, we use the ABP map to pull back the Monge-Amp\`ere measure to the normal bundle. By the area formula, this leads us to consider the product of the Hessian determinant of $w_\varepsilon$ with the Jacobian determinant of $\Phi_\varepsilon$. To compute this product at contact points, we construct a local function $Q_\varepsilon$ touching $w_\varepsilon$ from above. Its gradient along $\Phi_\varepsilon$ is explicit, so its Hessian can be computed by differentiating the ABP map.
\begin{lemma}[Hessian density under the ABP map]
\label{lem:normal-density}
There exists $\varepsilon_0>0$ such that, for every
$0<\varepsilon<\varepsilon_0$, the differential
$D\Phi_\varepsilon(x,y)$ is invertible whenever
$x\in\operatorname{int}\Sigma$ and $\rho(x,y)\le1$.

Let $\mathcal U$ be any open neighborhood of such a pair
on which $\Phi_\varepsilon$ is a $C^{1,\alpha}$
diffeomorphism onto its image. Define $Q_\varepsilon$
on $\Phi_\varepsilon(\mathcal U)$ by
\begin{equation}\label{eq:upper-branch}
 Q_\varepsilon
 =\left(u+\frac{\varepsilon}{2}\rho^2\right)
   \circ\left(\Phi_\varepsilon|_{\mathcal U}\right)^{-1}.
\end{equation}
Then $Q_\varepsilon\in C^{2,\alpha}$,
$\nabla Q_\varepsilon \circ \Phi_\varepsilon=\tau_\varepsilon v$
on $\mathcal U$, and
\[
 Q_\varepsilon\ge w_\varepsilon
 \quad\text{on }
 \Phi_\varepsilon\bigl(\mathcal U\cap\{\rho<1\}\bigr).
\]
Moreover, the following exact identity holds:
\begin{equation}\label{eq:exact-normal-density}
\begin{split}
 \mathcal J_\varepsilon
 &\doteq\det(\mathrm{hess}\,Q_\varepsilon)(\Phi_\varepsilon)
                         |\det D\Phi_\varepsilon|\\
 &=\cosh(\varepsilon\rho)^{d-1}
   \det_{g_\Sigma}\left[
        B_y+\frac{\tanh(\varepsilon\rho)}{\rho}
                   \big(\rho^2g_\Sigma-du\otimes du\big)\right].
\end{split}
\end{equation}
The expression is continuous at $\rho=0$. In particular,
\[
 \sup_{\substack{x\in\operatorname{int}\Sigma,\ y\in N_x\Sigma\\
                  \rho(x,y)\le1}}
 \left|
 \mathcal J_\varepsilon(x,y)-\det_{g_\Sigma}B_y(x)
 \right|\longrightarrow0
 \qquad\text{as }\varepsilon\downarrow0.
\]
\end{lemma}
\begin{remark}
Note that $\mathcal J_\varepsilon$ is the density of the pullback of $\det(\mathrm{hess}\,Q_\varepsilon)\,dV$ under $\Phi_\varepsilon$ with respect to the natural measure $dy\,dV_\Sigma$ on the normal bundle. Its convergence to $\det B_y$ will allow us to express the limiting Monge-Amp\`ere mass in terms of quantities defined on $\Sigma$ and its normal bundle.
\end{remark}

\begin{proof}[Proof of Lemma \ref{lem:normal-density}]
Fix $(\bar x,\bar y)\in N\Sigma$ with
$\bar x\in\operatorname{int}\Sigma$ and
$\rho(\bar x,\bar y)\leq1$.
Choose an orthonormal basis
$\{e_1,\ldots,e_n\}$ of $T_{\bar x}\Sigma$
such that the symmetric bilinear form $B_{\bar y}$
is diagonal. Let $(x^1,\ldots,x^n)$ be geodesic normal
coordinates on $\Sigma$ centered at $\bar x$,
with coordinate vectors $e_i$ at $\bar x$.
Choose a local orthonormal frame
$\{\nu_{n+1},\ldots,\nu_d\}$ of the normal bundle such that
\[
 \left\langle
 \overline\nabla_{e_i}\nu_\alpha,\nu_\beta
 \right\rangle=0
\]
at $\bar x$.
Writing
\[
 y=\sum_{\alpha=n+1}^{d}y^\alpha\nu_\alpha,
\]
we obtain local coordinates
$(x^1,\ldots,x^n,y^{n+1},\ldots,y^{d})$ on $N\Sigma$.

Consider the geodesic
\[
 \bar\gamma(t)
 =\exp_{\bar x}\big(t\,v(\bar x,\bar y)\big),
 \qquad 0\leq t\leq\varepsilon.
\]
Let $E_i(t)$ be the parallel transport
of $e_i$ along $\bar\gamma$,
and let $N_\alpha(t)$ be the parallel transport
of $\nu_\alpha$.
For $1\leq i\leq n$, let $X_i(t)$ be the Jacobi field
obtained by differentiating
\begin{equation}\label{e:Jacob}
     (t,x,y)\longmapsto\exp_x(t\,v(x,y))
\end{equation}
with respect to $x^i$ at $(\bar x,\bar y)$.
Then
\[
 X_i(0)=e_i,
\]
and the Gauss and Weingarten formulas give
\[
\begin{aligned}
 \overline D_tX_i(0)
 ={}&\nabla^\Sigma_{e_i}\nabla^\Sigma u
 -\sum_{j=1}^n\langle II(e_i,e_j),\bar y\rangle\,e_j\\
 &+II(e_i,\nabla^\Sigma u).
\end{aligned}
\]
In particular,
\[
 \left\langle
 \overline D_tX_i(0),e_j
 \right\rangle
 =B_{\bar y}(e_i,e_j).
\]
For $n+1\leq\alpha\leq d$, let $Y_\alpha(t)$
be the Jacobi field obtained by differentiating \eqref{e:Jacob}
with respect to the normal coordinate $y^\alpha$.
Its initial conditions are
\[
 Y_\alpha(0)=0,\qquad
 \overline D_tY_\alpha(0)=\nu_\alpha.
\]

As in Brendle's ABP argument,
we represent the Jacobi fields in the parallel
orthonormal frame
\[
 \mathcal E_A(t)=
 \begin{cases}
 E_A(t),&1\leq A\leq n,\\
 N_A(t),&n+1\leq A\leq d.
 \end{cases}
\]
Set
\[
 \mathcal J_A(t)=
 \begin{cases}
 X_A(t),&1\leq A\leq n,\\
 Y_A(t),&n+1\leq A\leq d,
 \end{cases}
\]
and define the $d\times d$ matrix
\[
 P_{AB}(t)
 =\langle\mathcal J_A(t),\mathcal E_B(t)\rangle.
\]
Thus the Jacobi fields are represented by the rows of $P(t)$.
Their initial conditions give
\begin{equation}\label{eq:P-initial}
 P(0)=
 \begin{pmatrix}
 I_n&0\\
 0&0
 \end{pmatrix},
 \qquad
 P'(0)=
 \begin{pmatrix}
 B_{\bar y}&N\\
 0&I_{m}
 \end{pmatrix},
\end{equation}
where
\[
 N_{i\beta}
 =\langle II(e_i,\nabla^\Sigma u),\nu_\beta\rangle.
\]
We next introduce the curvature matrix
\[
 S_{AB}(t)
 =\left\langle
 \overline R(\mathcal E_A(t),\bar\gamma'(t))
 \bar\gamma'(t),\mathcal E_B(t)
 \right\rangle.
\]
The Jacobi equation gives
\begin{equation}\label{eq:P-Jacobi}
 P''(t)=-P(t)S(t).
\end{equation}
Since $\HH^d$ has constant sectional curvature $-1$,
\[
\begin{aligned}
 S_{AB}(t)
 ={}&-\rho^2\delta_{AB}\\
 &+\langle\bar\gamma'(t),\mathcal E_A(t)\rangle
   \langle\bar\gamma'(t),\mathcal E_B(t)\rangle.
\end{aligned}
\]
Both $\bar\gamma'$ and the frame $\mathcal E_A$
are parallel along $\bar\gamma$.
Consequently $S(t)$ is independent of $t$.
Writing
\[
 v=v(\bar x,\bar y)
 =\nabla^\Sigma u+\bar y,
 \qquad \rho=|v|,
\]
we obtain the explicit block matrix
\begin{equation}\label{eq:curvature-matrix}
 S=
 \begin{pmatrix}
 -\rho^2 I_n+\nabla^\Sigma u\otimes\nabla^\Sigma u
 &
 \nabla^\Sigma u\otimes\bar y
 \\[2mm]
 \bar y\otimes\nabla^\Sigma u
 &
 -\rho^2 I_{m}+\bar y\otimes\bar y
 \end{pmatrix}.
\end{equation}
Equivalently,
\[
 S=-\rho^2 I_d+v\otimes v.
\]
In particular,
\begin{equation}\label{eq:P-hyperbolic}
 P''(t)=\rho^2P(t)-P(t)(v\otimes v).
\end{equation}

We now solve this matrix equation explicitly.
Since
\[
 (v\otimes v)^2=\rho^2(v\otimes v),
\]
for $\rho>0$ define
\[
 C(t)
 =\cosh(t\rho)I_d
  +\frac{1-\cosh(t\rho)}{\rho^2}\,v\otimes v
\]
and
\[
 D(t)
 =\frac{\sinh(t\rho)}{\rho}I_d
  +\frac{t-\dfrac{\sinh(t\rho)}{\rho}}{\rho^2}
       \,v\otimes v.
\]
A direct computation gives
\[
 C(0)=I_d,\qquad C'(0)=0,
 \qquad
 D(0)=0,\qquad D'(0)=I_d.
\]
Moreover,
\[
 C''(t)=-C(t)S,\qquad D''(t)=-D(t)S.
\]
Therefore the solution of \eqref{eq:P-hyperbolic}
with initial conditions \eqref{eq:P-initial} is
\begin{equation}\label{eq:P-solution}
 P(t)=P(0)C(t)+P'(0)D(t).
\end{equation}
Differentiating,
\begin{equation}\label{eq:P-prime}
 P'(t)=P(0)C'(t)+P'(0)C(t),
\end{equation}
where
\[
 C'(t)
 =\rho\sinh(t\rho)I_d
  -\frac{\sinh(t\rho)}{\rho}\,v\otimes v.
\]
All these expressions admit smooth extensions across $\rho=0$,
obtained by taking the corresponding limits.

We first establish local invertibility of $\Phi_\varepsilon$.
Uniformly for $\rho\leq1$,
\[
 C(\varepsilon)=I_d+O(\varepsilon^2),
 \qquad
 D(\varepsilon)=\varepsilon I_d+O(\varepsilon^3).
\]
Thus
\[
 P(\varepsilon)
 =P(0)+\varepsilon P'(0)+O(\varepsilon^2).
\]
More precisely, using \eqref{eq:P-initial},
\[
 P(\varepsilon)=
 \begin{pmatrix}
 I_n+O(\varepsilon)
 &
 \varepsilon N+O(\varepsilon^2)
 \\
 O(\varepsilon^3)
 &
 \varepsilon I_{m}+O(\varepsilon^3)
 \end{pmatrix}.
\]
The coordinate derivatives of $\Phi_\varepsilon$ are
$X_i(\varepsilon)$ and $Y_\alpha(\varepsilon)$.
Consequently,
\begin{equation}\label{eq:Phi-Jacobian}
|\det D\Phi_\varepsilon|
 =\det P(\varepsilon)
 =\varepsilon^{m}(1+O(\varepsilon))>0
\end{equation}
for all sufficiently small $\varepsilon$.
All estimates are uniform on $\{\rho\leq1\}$, so there is
a single $\varepsilon_0>0$, independent of $(\bar x,\bar y)$,
for which $D\Phi_\varepsilon(\bar x,\bar y)$ is invertible
whenever $0<\varepsilon<\varepsilon_0$.
Near boundary points the same estimates follow by locally
extending $F$ and $u$ across the boundary.

Choose an open neighborhood $\mathcal U$ of $(\bar x,\bar y)$
on which $\Phi_\varepsilon$ is a $C^{1,\alpha}$
diffeomorphism onto its image, and define $Q_\varepsilon$
on $\Phi_\varepsilon(\mathcal U)$ by \eqref{eq:upper-branch}.
Thus
\[
 Q_\varepsilon(\Phi_\varepsilon(x,y))
 =u(x)+\frac{\varepsilon}{2}\rho(x,y)^2
 \qquad\text{for }(x,y)\in\mathcal U.
\]
No global injectivity is required.
We claim that
\[
 \nabla Q_\varepsilon(\Phi_\varepsilon(x,y))
 =\tau_\varepsilon v(x,y).
\]
Indeed, for every Jacobi field $J$ arising from a variation
of $(x,y)$, the function
\[
 t\longmapsto\langle\bar\gamma'(t),J(t)\rangle
\]
is affine, since
\[
 \frac{d^2}{dt^2}\langle\bar\gamma',J\rangle
 =\langle\bar\gamma',\overline D_t^2J\rangle=0.
\]
It follows that, as one-forms on the normal bundle,
\[
\begin{aligned}
 \langle\tau_\varepsilon v,D\Phi_\varepsilon\rangle
 &=\langle v,J(0)\rangle
   +\varepsilon\langle v,\overline D_tJ(0)\rangle\\
 &=du+\varepsilon\,d\left(\frac{\rho^2}{2}\right).
\end{aligned}
\]
On the other hand, differentiating the definition
of $Q_\varepsilon$ gives
\[
 dQ_\varepsilon\circ D\Phi_\varepsilon
 =du+\varepsilon\,d\left(\frac{\rho^2}{2}\right).
\]
Since $D\Phi_\varepsilon$ is invertible,
the claimed gradient identity follows.
The right-hand side is $C^{1,\alpha}$ in local coordinates,
and hence $Q_\varepsilon\in C^{2,\alpha}$.
Moreover, for $(x,y)\in\mathcal U$ with $\rho<1$,
\[
\begin{aligned}
 w_\varepsilon(\Phi_\varepsilon(x,y))
 &\leq U_\varepsilon(\Phi_\varepsilon(x,y))\\
 &\leq u(x)+\frac{\varepsilon}{2}\rho^2\\
 &=Q_\varepsilon(\Phi_\varepsilon(x,y)).
\end{aligned}
\]
Thus $Q_\varepsilon\ge w_\varepsilon$ on
$\Phi_\varepsilon(\mathcal U\cap\{\rho<1\})$.

We now compute the Hessian density.
Differentiating the gradient identity shows that,
with our row convention, the Hessian endomorphism $\mathrm{hess}\,Q_\varepsilon$
is represented by
\[
 P(\varepsilon)^{-1}P'(\varepsilon).
\]
Therefore
\begin{equation}\label{eq:Hessian-density-P}
\begin{aligned}
 &\det(\mathrm{hess}\,Q_\varepsilon)
       (\Phi_\varepsilon)\,|\det D\Phi_\varepsilon|\\
 &\qquad=
 \det\big(P(\varepsilon)^{-1}P'(\varepsilon)\big)
 \det P(\varepsilon)\\
 &\qquad=\det P'(\varepsilon).
\end{aligned}
\end{equation}
By \eqref{eq:P-prime},
\[
 P'(\varepsilon)
 =P(0)C'(\varepsilon)+P'(0)C(\varepsilon).
\]
Factoring $C(\varepsilon)$ on the right, we obtain
\[
\begin{aligned}
 \det P'(\varepsilon)
 ={}&\det\big(
 P'(0)+P(0)C'(\varepsilon)C(\varepsilon)^{-1}
 \big)\\
 &\cdot\det C(\varepsilon).
\end{aligned}
\]
The explicit expression for $C(t)$ shows that
\[
 \det C(\varepsilon)
 =\cosh(\varepsilon\rho)^{d-1}.
\]
Furthermore, a direct computation gives
\[
 C'(\varepsilon)C(\varepsilon)^{-1}
 =\rho\tanh(\varepsilon\rho)I_d
  -\frac{\tanh(\varepsilon\rho)}{\rho}\,v\otimes v.
\]
Using the block form of $P(0)$ and $P'(0)$, the matrix
\[
 P'(0)+P(0)C'(\varepsilon)C(\varepsilon)^{-1}
\]
is block upper triangular, with lower right block $I_{m}$.
Its upper left block is
\[
 B_{\bar y}
 +\rho\tanh(\varepsilon\rho)I_n
 -\frac{\tanh(\varepsilon\rho)}{\rho}
       \,\nabla^\Sigma u\otimes\nabla^\Sigma u.
\]
Consequently,
\[
\begin{aligned}
 \det P'(\varepsilon)
 ={}&\cosh(\varepsilon\rho)^{d-1}\\
 &\cdot\det\left[
 B_{\bar y}
 +\frac{\tanh(\varepsilon\rho)}{\rho}
       \big(\rho^2g_\Sigma-du\otimes du\big)
 \right].
\end{aligned}
\]
Together with \eqref{eq:Hessian-density-P},
this proves the exact identity
\[
\begin{aligned}
 \mathcal J_\varepsilon
 &=\det(\mathrm{hess}\,Q_\varepsilon)
       (\Phi_\varepsilon)\,|\det D\Phi_\varepsilon|\\
 &=\cosh(\varepsilon\rho)^{d-1}
   \det\left[
   B_y+\frac{\tanh(\varepsilon\rho)}{\rho}
       \big(\rho^2g_\Sigma-du\otimes du\big)
   \right].
\end{aligned}
\]
Finally, the factor $\tanh(\varepsilon\rho)/\rho$
extends continuously across $\rho=0$,
with value $\varepsilon$.
Since $\rho\leq1$,
\[
 \cosh(\varepsilon\rho)^{d-1}=1+O(\varepsilon^2)
\]
and
\[
 \frac{\tanh(\varepsilon\rho)}{\rho}
       \big(\rho^2g_\Sigma-du\otimes du\big)
 =O(\varepsilon)
\]
uniformly.
As $B_y$ is uniformly bounded on the compact normal
disk bundle $\{\rho\leq1\}$, we conclude that
\[
 \sup_{\substack{x\in\operatorname{int}\Sigma,\ y\in N_x\Sigma\\
                  \rho(x,y)\le1}}
 \left|
 \mathcal J_\varepsilon(x,y)-\det_{g_\Sigma}B_y(x)
 \right|\longrightarrow0.
\]
\end{proof}

\begin{remark}
The Jacobian determinant $|\det D\Phi_\varepsilon|$ tends
to zero at order $\varepsilon^{m}$.
It is the product in \eqref{eq:exact-normal-density} that
converges to $\det B_y$. 
\end{remark}

\subsection{The ABP estimate on the normal bundle}
For $x\in\Sigma$, following \cite{HanXu}, set
\[
 \displaystyle \vartheta(x)=\#\{x'\in\Sigma:(F(x'),u(x'))=(F(x),u(x))\}.
\]
Since $\Sigma$ is compact and $F$ is locally injective, $\vartheta$ is finite and $\{x:\vartheta(x)\ge k\}$ is closed for each $k\ge1$. Inspired by \cite[Theorem 1.1(i)]{HanXu}, we prove the following

\begin{proposition}\label{prop:weighted-abp}
For $0<t<1$ one has
\begin{equation}\label{eq:exact-slope-limit}
 \displaystyle
 L(t)\doteq\int_{\mathcal C\cap\{\rho^2<t\}}
 \frac{\det B_y}{\vartheta(x)}\,dy\,dV_\Sigma
 =\lim_{\varepsilon\downarrow0}M_{w_\varepsilon}(\sqrt{t}).
\end{equation}
The function $L(t)-\omega_dt^{d/2}$ is nondecreasing and convex on $(0,1)$.
Consequently, for $0\le s<t\le1$,
\begin{equation}\label{eq:annular-abp}
 \omega_d(t^d-s^d)
 \le\int_{\mathcal C\cap\{s<\rho<t\}}\det B_y\,\dd y\dV_\Sigma .
\end{equation}
\end{proposition}
\begin{proof}
We first identify the limit of the regularized contacts. Write
$v=v(x,y)$. If $(x,y)\in E_{\varepsilon_j}$ along a sequence $\varepsilon_j\downarrow0$, put \[
z_j=\exp_{F(x)}(\varepsilon_j v)=\Phi_{\epsilon_j}(x,y).\]
Convexity, $w_{\varepsilon_j}\le w$ and \eqref{eq:contact-gradient} give, for every $q\in\HH^d$,
\[
\displaystyle w(q)\ge w_{\varepsilon_j}(q)\ge
w_{\varepsilon_j}(q)
\geq w_{\varepsilon_j}(z_j)
+\langle\nabla w_{\varepsilon_j}(z_j),
\exp_{z_j}^{-1}q\rangle
\ge u(x)+\tfrac12\varepsilon_j\rho^2+
 \ip{\tau_{\varepsilon_j}v}{\exp_{z_j}^{-1}q}.
\]
As $z_j\to F(x)$, this gives the inequality in \eqref{eq:contact}. Taking $q=F(x)$ gives $w(F(x))\ge u(x)$, and using $w\circ F\le u$ yields $w(F(x))=u(x)$. In particular, $(x,y)\in\mathcal C$.

Conversely, suppose $(x,y)\in\mathcal C$. We show that $(x,y)\in E_\varepsilon$ for all $\varepsilon\in (0,1]$. To this end, consider
\[
\displaystyle j_\varepsilon(z)=\inf_{q\in\HH^d}\{w(q)+\chi_\varepsilon(d(q,z))\}.
\]
The distance is convex along pairs of geodesics. As $\chi_\varepsilon$ is convex and nondecreasing, the function $(q,z)\mapsto w(q)+\chi_\varepsilon(d(q,z))$ is convex on $\mathbb H^d\times\mathbb H^d$. Its infimum in $q$, i.e. $j_\epsilon(z)$, is therefore convex in $z$; see for instance \cite[Lemma 3.1]{AzagraFerrera}. It is finite since $w$ is bounded below, and is one-Lipschitz in $z$. Taking $q=F(x')$ for each $x'\in\Sigma$ gives 
\[
j_\varepsilon(z)
\leq u(x')+\chi_\varepsilon(d(F(x'),z))
\qquad\forall x'\in\Sigma,
\]
and, minimizing over $x'$,
$j_\varepsilon\le U_\varepsilon$, hence $j_\varepsilon\le w_\varepsilon$. At $z_0\dot=\exp_{F(x)}(\varepsilon v)=\Phi_\varepsilon(x,y)$, the convex function $q\mapsto\chi_\varepsilon(d(q,z_0))$ has gradient $-v$ at $F(x)$, since $\rho<1$. We have\[
 \psi(q)\geq\psi(F(x))-\langle v,\exp_{F(x)}^{-1}q\rangle.
\]
Since $(x,y)\in\mathcal C$, we deduce
\[
 w(q)+\psi(q)\geq w(F(x))+\psi(F(x)).
\]
This shows that $q=F(x)$ attains the infimum in the definition
of $j_\varepsilon(z_0)$. Thus
\[
\displaystyle u(x)+\tfrac12\varepsilon\rho^2=j_\varepsilon(z_0)
 \le w_\varepsilon(z_0)\le U_\varepsilon(z_0)\le u(x)+\tfrac12\varepsilon\rho^2
\]
and $(x,y)\in E_\varepsilon$. It follows that $\chi_{E_\varepsilon}\to\chi_{\mathcal C}$ pointwise on $\{\rho<1\}$.

We now compute the multiplicity in the area formula, as in the Euclidean identity of \cite[Theorem 1.1(i)]{HanXu}. Lemmas \ref{lem:contact-localization} and \ref{lem:epsilon-coverage} localize the integral defining $M_{w_\varepsilon}(\sqrt{t})$ to the image of $E_\varepsilon$. For a point $z=\Phi_\varepsilon(x,y)$ in this image, \eqref{eq:contact-gradient} determines both
\[
\displaystyle F(x)=\exp_z(-\varepsilon\nabla w_\varepsilon(z)),\qquad
 u(x)=w_\varepsilon(z)-\tfrac12\varepsilon|\nabla w_\varepsilon(z)|^2.
\]
Every $x'$ with this same pair of values attains the minimum defining $U_\varepsilon(z)$, namely
\[x' =\operatorname*{argmin}_{x\in\Sigma}\{u(x)+\chi_\varepsilon(d(z,F(x)))\}=\operatorname*{argmin}_{q\in\Sigma} G(q), 
\]
where $G(q)=\varepsilon u(q)+\frac{1}{2}d(F(q),z)$. By the boundary argument and the first variation in Lemma \ref{lem:epsilon-coverage}, $x'\in\operatorname*{int} \Sigma$. Moreover, $dG|_{x'}=0$ implies that \[
y'=\frac1\varepsilon\exp_{F(x')}^{-1}z
-\nabla^\Sigma u(x')\in N_{x'}\Sigma,
\]
so that $\Phi_\varepsilon(x',y')
=z$ and
$(x',y')\in E_\varepsilon$. The multiplicity at $z$ is therefore $\vartheta(x)$.

On each neighborhood $D$ where $\Phi_\varepsilon$ is invertible, $\nabla (Q_\varepsilon - w_\varepsilon)$ is Lipschitz and vanishes on $\Phi_\varepsilon(D\cap E_\varepsilon)$, by \eqref{eq:contact-gradient} and Lemma \ref{lem:normal-density}. Then the Hessians of $Q_\varepsilon$ and of $w_\varepsilon$ agree almost everywhere there; see for instance \cite[Theorem 6.19]{LiebLoss}. Since $\Phi_\varepsilon$ is a local diffeomorphism, these identities hold at $\Phi_\varepsilon(x,y)$ for almost every $(x,y)\in D\cap E_\varepsilon$. The area formula and \eqref{eq:exact-normal-density} now give
\[
\displaystyle
 M_{w_\varepsilon}(\sqrt{t})
 =\int_{E_\varepsilon\cap\{\rho^2<t\}}
 \frac{\mathcal{J}_\varepsilon}{\vartheta(x)}\,dy\,dV_\Sigma.
\]
Lemma \ref{lem:normal-density} gives uniform convergence of $\mathcal J_\varepsilon$ to $\det B_y$ on $\{\rho\le\sqrt t\}$. This set has finite measure, so the pointwise convergence of the characteristic functions gives \eqref{eq:exact-slope-limit} by dominated convergence. The monotonicity and convexity of $M_{w_\varepsilon}$ obtained in Proposition \ref{prop:c11-mass} pass to the pointwise limit. Monotonicity gives \eqref{eq:annular-abp}, since $\vartheta\ge1$ and each level of $\rho$ has zero fiber volume. The endpoints follow by monotone convergence.
\end{proof}

\subsection{The Michael--Simon inequality}

\begin{proof}[Proof of Theorem \ref{thm:compact} in codimensions two and four] By replacing $h$ with $h+\varepsilon$ and then letting $\varepsilon\to 0$, it suffices to prove the inequality for strictly positive functions.

We first assume that $\Sigma$ is connected.

Let $h$ be a positive smooth function on $\Sigma$.
Notice that
\[
\int_\Sigma
\sqrt{|\nabla^\Sigma h|^2+h^2|H|^2}\dV
+
\int_{\partial\Sigma}h\dA>0.
\]
Indeed, otherwise $\partial\Sigma=\varnothing$,
$h$ is constant, and $H=0$. Thus $\Sigma$
would be a compact minimal submanifold of
$\HH^{n+m}$, which is impossible; see for instance \cite[Corollary 1.28]{PigolaSetti2014}.

After multiplying $h$ by a positive constant,
we may assume that
\begin{equation}\label{eq:MS-normalization}
\begin{aligned}
&\int_\Sigma
\sqrt{|\nabla^\Sigma h|^2+h^2|H|^2}\dV
+\int_{\partial\Sigma}h\dA\\
&\qquad=
n\int_\Sigma h^{\frac{n}{n-1}}\dV.
\end{aligned}
\end{equation}
Consider the Neumann problem
\begin{equation}\label{eq:MS-Neumann}
\begin{cases}
\divg^\Sigma(h\nabla^\Sigma u)
=
nh^{\frac{n}{n-1}}
-\sqrt{|\nabla^\Sigma h|^2+h^2|H|^2},
&\text{in }\Sigma,\\[1mm]
\partial_\eta u=1,
&\text{on }\partial\Sigma.
\end{cases}
\end{equation}
The normalization \eqref{eq:MS-normalization}
is precisely the compatibility condition
for this problem. Since $h$ is smooth and
strictly positive, standard elliptic theory
gives a solution $u\in C^{2,\alpha}(\Sigma)$
for every $0<\alpha<1$.

Let $w$ be the convex envelope associated
with $u$ introduced in Section \ref{sec:envelope}, and let
$\mathcal C\subset N\Sigma$ be the normal
contact set defined in \eqref{eq:contact}. For every $(x,y)\in\mathcal C$, we have
\[
|\nabla^\Sigma u(x)|^2+|y|^2<1,
\qquad B_y\geq0.
\]
Expanding \eqref{eq:MS-Neumann}, we obtain
\[
\begin{aligned}
\tr^\Sigma B_y
={}&\Delta^\Sigma u-\langle H,y\rangle\\
={}&nh^{\frac1{n-1}}
-\frac{1}{h}
\sqrt{|\nabla^\Sigma h|^2+h^2|H|^2}\\
&-\frac1h
\left(
\langle\nabla^\Sigma h,\nabla^\Sigma u\rangle
+h\langle H,y\rangle
\right).
\end{aligned}
\]
By the Cauchy--Schwarz inequality,
\[
\begin{aligned}
&\langle\nabla^\Sigma h,\nabla^\Sigma u\rangle
+h\langle H,y\rangle\\
&\qquad\geq
-\sqrt{|\nabla^\Sigma h|^2+h^2|H|^2}
\sqrt{|\nabla^\Sigma u|^2+|y|^2}\\
&\qquad\geq
-\sqrt{|\nabla^\Sigma h|^2+h^2|H|^2}.
\end{aligned}
\]
Consequently,
\begin{equation}\label{eq:trace}
\tr^\Sigma B_y
\leq nh^{\frac1{n-1}}.
\end{equation}
Since $B_y$ is positive semidefinite
on $\mathcal C$, the arithmetic--geometric
mean inequality gives
\begin{equation}\label{eq:MS-determinant}
0\leq\det B_y
\leq
\left(\frac{\tr^\Sigma B_y}{n}\right)^n
\leq h^{\frac{n}{n-1}}.
\end{equation}
Suppose first that $m=2$. We apply Proposition \ref{prop:weighted-abp}.
For every $0<s<t<1$, we have
\[
\omega_{n+2}(t^{n+2}-s^{n+2})
\leq
\int_{\mathcal C\cap\{s<\rho<t\}}
\det B_y\,\dd y\dV_\Sigma.
\]
Using \eqref{eq:MS-determinant}, we obtain
\[
\begin{aligned}
\omega_{n+2}(t^{n+2}-s^{n+2})\leq
\int_\Sigma h^{\frac{n}{n-1}}
\left|
\left\{
y\in N_x\Sigma:
s^2<|\nabla^\Sigma u(x)|^2+|y|^2<t^2
\right\}
\right|\dV_\Sigma(x).
\end{aligned}
\]
Since the normal bundle has rank two, setting
$a=|\nabla^\Sigma u(x)|$, we have
\[
\begin{aligned}
\left|
\left\{
y\in N_x\Sigma:
s^2<a^2+|y|^2<t^2
\right\}
\right|
&=
\pi\left[
(t^2-a^2)_+-(s^2-a^2)_+
\right]\\
&\leq\pi(t^2-s^2).
\end{aligned}
\]
Therefore
\[
\omega_{n+2}(t^{n+2}-s^{n+2})
\leq
\pi(t^2-s^2)
\int_\Sigma h^{\frac{n}{n-1}}\dV.
\]
Dividing by $t^2-s^2$ and letting
$s\uparrow t$, we find
\begin{equation}\label{eq:MS-shell-quotient}
\frac{n+2}{2}\omega_{n+2}t^n
\leq
\pi\int_\Sigma h^{\frac{n}{n-1}}\dV.
\end{equation}
Letting $t\uparrow1$ gives
\[
\frac{n+2}{2\pi}\omega_{n+2}
\leq
\int_\Sigma h^{\frac{n}{n-1}}\dV.
\]
Since
\[
(n+2)\omega_{n+2}=2\pi\omega_n,
\]
we conclude that
\begin{equation}\label{eq:MS-normalized}
\omega_n
\leq
\int_\Sigma h^{\frac{n}{n-1}}\dV.
\end{equation}
Suppose now that $m=4$. Following the proof of \cite[Theorem 1.2]{HanXu}, we compare the integrals over two adjacent annuli in the squared slope variable. Fix $x\in\Sigma$ with $|\nabla^\Sigma u(x)|<1$. On the relatively closed convex set $\mathcal C_x$ in the normal ball $\{|y|^2<1-|\nabla^\Sigma u(x)|^2\}$, the expression
\[
\left(\frac{\det B_y}{\vartheta(x)}\right)^{1/n}
\]
is continuous and concave in $y$, since $B_y$ depends affinely on $y$ and $\det^{1/n}$ is concave on the cone of nonnegative symmetric matrices by the Minkowski determinant inequality. Moreover, by \eqref{eq:MS-determinant}, it is bounded above by $h(x)^{1/(n-1)}$.

Fix $t,\ell>0$ with $t+2\ell<1$. The coarea formula in the normal fiber gives
\[
\begin{aligned}
&\int_{\substack{y\in\mathcal C_x\\
                t+\ell\leq\rho(x,y)^2<t+2\ell}}
       \frac{\det B_y}{\vartheta(x)}\,dy
-
 \int_{\substack{y\in\mathcal C_x\\
                 t\leq\rho(x,y)^2<t+\ell}}
       \frac{\det B_y}{\vartheta(x)}\,dy\\
&\qquad =
\frac12\int_t^{t+\ell}
\left[
 \int_{\substack{y\in\mathcal C_x\\ \rho(x,y)^2=q+\ell}}
       \frac{\det B_y}{\vartheta(x)|y|}\,d\mathcal H^3(y)
-
 \int_{\substack{y\in\mathcal C_x\\ \rho(x,y)^2=q}}
       \frac{\det B_y}{\vartheta(x)|y|}\,d\mathcal H^3(y)
\right]\,dq .
\end{aligned}
\]
Here a surface integral at a level at or below $|\nabla^\Sigma u(x)|^2$ is interpreted as zero.

To estimate the integrand, let $s=q-|\nabla^\Sigma u(x)|^2>0$.
The surface integral at level $q$ can be written as
\[
\int_{\substack{y\in\mathcal C_x\\ \rho(x,y)^2=q}}
       \frac{\det B_y}{\vartheta(x)|y|}\,d\mathcal H^3(y)
=
s\int_{\substack{\theta\in S^3\\
                 \sqrt{s}\,\theta\in\mathcal C_x}}
       \frac{\det B_{\sqrt{s}\,\theta}}{\vartheta(x)}\,d\theta.
\]
Thus \cite[Lemma 3.4, (3.11)]{HanXu} bounds the difference in brackets by $|S^3|\ell h(x)^{n/(n-1)}$ for almost every $q$ with $q>|\nabla^\Sigma u(x)|^2$. If $q\leq|\nabla^\Sigma u(x)|^2<q+\ell$, only the first surface integral contributes. By \eqref{eq:MS-determinant}, it is bounded above by
\[
|S^3|\bigl(q+\ell-|\nabla^\Sigma u(x)|^2\bigr)
h(x)^{n/(n-1)}
\leq |S^3|\ell h(x)^{n/(n-1)}.
\]
Both surface integrals vanish if $q+\ell\leq|\nabla^\Sigma u(x)|^2$. For $|\nabla^\Sigma u(x)|\geq1$, the fiber $\mathcal C_x$ is empty.

Since $|S^3|=2\pi^2$, the difference between the two annular integrals is therefore at most $\pi^2\ell^2 h(x)^{n/(n-1)}$. Integrating over $\Sigma$ and using the definition of $L$ in \eqref{eq:exact-slope-limit}, we obtain
\[
L(t+2\ell)-2L(t+\ell)+L(t)
\leq \pi^2\ell^2\int_\Sigma h^{n/(n-1)}\,dV_\Sigma.
\]
On the other hand, the convexity of $L(t)-\omega_d t^{d/2}$ in Proposition \ref{prop:weighted-abp} gives
\[
\omega_d\bigl[(t+2\ell)^{d/2}-2(t+\ell)^{d/2}+t^{d/2}\bigr]
\leq L(t+2\ell)-2L(t+\ell)+L(t).
\]
Dividing by $\ell^2$, letting $\ell\downarrow0$, and then letting $t\uparrow1$, we find
\[
\frac{d(d-2)}4\,\omega_d
\leq \pi^2\int_\Sigma h^{n/(n-1)}\,dV_\Sigma.
\]
Since $d=n+4$ and $d(d-2)\omega_d=4\pi^2\omega_n$, this proves \eqref{eq:MS-normalized} also in codimension four.

We now remove the normalization \eqref{eq:MS-normalization}.
For an arbitrary positive smooth function $h$,
apply \eqref{eq:MS-normalized} to
\[
\widetilde h
=
\left(
\frac{
\displaystyle
\int_\Sigma
\sqrt{|\nabla^\Sigma h|^2+h^2|H|^2}\dV
+\int_{\partial\Sigma}h\dA
}{
\displaystyle
n\int_\Sigma h^{\frac{n}{n-1}}\dV
}
\right)^{n-1}h.
\]
This gives
\[
\omega_n
\leq
\frac{
\left(
\displaystyle
\int_\Sigma
\sqrt{|\nabla^\Sigma h|^2+h^2|H|^2}\dV
+\int_{\partial\Sigma}h\dA
\right)^{n
}}{
\displaystyle
n^{n}
\left(
\int_\Sigma h^{\frac{n}{n-1}}\dV
\right)^{n-1}
}.
\]
Rearranging, we obtain
\[
\begin{aligned}
&\int_\Sigma
\sqrt{|\nabla^\Sigma h|^2+h^2|H|^2}\dV
+\int_{\partial\Sigma}h\dA\\
&\qquad\geq
n\omega_n^{1/n}
\left(
\int_\Sigma h^{\frac{n}{n-1}}\dV
\right)^{\frac{n-1}{n}}.
\end{aligned}
\]
Finally, if $\Sigma$ is disconnected,
we apply the preceding inequality to each
connected component and sum. Since
$0<(n-1)/n<1$, the inequality
\[
\sum_j a_j^{\frac{n-1}{n}}
\geq
\left(\sum_j a_j\right)^{\frac{n-1}{n}}
\]
for nonnegative numbers $a_j$ yields
the same conclusion.
\end{proof}
\begin{remark}[Where codimension enters]\label{rem:codimension}
The contact matrix $B_y$ is $n\times n$, and neither
the trace estimate leading to \eqref{eq:MS-determinant}
nor the determinant AM--GM inequality imposes a codimension
restriction. In codimension two, the sharp constant comes from the estimate for the area of planar annuli used to derive \eqref{eq:MS-shell-quotient}.
In one normal dimension the length of the corresponding one-dimensional regions
has an unbounded derivative near a vanishing normal radius.
There is no need to estimate it: a totally geodesic inclusion
adds a zero second fundamental form component and allows the
planar calculation.

For $m>4$, the same argument gives \eqref{eq:compact} with $n(\omega_{n+m-4}/\omega_{m-4})^{1/n}$ in place of $n\omega_n^{1/n}$. Indeed, in a local orthonormal normal frame write $y=(\zeta,\beta)\in\RR^4\times\RR^{m-4}$. For fixed $x$ and $\beta$, the contact slice
\[
\{\zeta\in\mathbb R^4:(\zeta,\beta)\in\mathcal C_x\}
\]
is convex and relatively closed in the ball of squared radius $1-|\nabla^\Sigma u(x)|^2-|\beta|^2$, whenever this radius is positive. On this slice,
\[
\left(\frac{\det B_{(\zeta,\beta)}}{\vartheta(x)}\right)^{1/n}
\]
is continuous and concave in $\zeta$, and is bounded above by $h(x)^{1/(n-1)}$ by \eqref{eq:MS-determinant}.

Since
\[
\rho(x,(\zeta,\beta))^2
=|\nabla^\Sigma u(x)|^2+|\beta|^2+|\zeta|^2,
\]
the two adjacent annuli in the slice have squared radial thresholds obtained by subtracting $|\nabla^\Sigma u(x)|^2+|\beta|^2$ from $t,t+\ell,t+2\ell$. The preceding four-dimensional estimate therefore bounds the
difference between the integrals of $\det B_{(\zeta,\beta)}/\vartheta(x)$ over the outer and inner annuli by $\pi^2\ell^2 h(x)^{n/(n-1)}$. Only $|\beta|<1$ can contribute. Integrating first in $\beta$
and then over $\Sigma$, we obtain
\[
L(t+2\ell)-2L(t+\ell)+L(t)
\leq \pi^2\ell^2\omega_{m-4}
      \int_\Sigma h^{n/(n-1)}\,dV_\Sigma.
\]
Combining this estimate with the convexity of $L(t)-\omega_d t^{d/2}$, dividing by $\ell^2$, and letting
$\ell\downarrow0$ and then $t\uparrow1$, we obtain
\[
\frac{d(d-2)}{4}\,\omega_d
\leq \pi^2\omega_{m-4}\int_\Sigma h^{n/(n-1)}\,dV_\Sigma.
\]
The identity $d(d-2)\omega_d=4\pi^2\omega_{d-4}$ and the same normalization as above give the stated constant. We do not claim optimality in these codimensions. In Euclidean space, the same integration over four-dimensional sections, using \cite[Lemma 3.4]{HanXu}, also gives the constant above. For $m>4$, this improves
the constant in \cite{Brendle} by the factor $\bigl((n+m-2)/(m-2)\bigr)^{1/n}$.
\end{remark}

\section{Consequences, sharpness, and equality}\label{sec:consequences}
\begin{proof}[End of the proof of Theorem \ref{thm:compact}]
For $1\le m<4$, compose the immersion with the totally geodesic
inclusion $\HH^{n+m}\hookrightarrow\HH^{n+4}$, obtained by intersecting
the hyperboloid with a Lorentzian linear subspace. By \eqref{eq:gauss},
this inclusion has zero second fundamental form. The composition
therefore has the same induced metric and the same length of its
mean-curvature vector. Applying the codimension-four inequality
proves the result in all lower codimensions.
\end{proof}

\begin{proof}[Proof of Corollary \ref{thm:global}]
If $h=0$, the assertion is immediate. Otherwise choose a compact smooth domain $K\subset\Sigma$ containing
$\spt h$ in its interior. Since $h=0$ on $\partial K$,
applying Theorem \ref{thm:compact} to $K$ yields
\eqref{eq:global}.
\end{proof}

\begin{proof}[Proof of Corollary \ref{cor:iso}]
Include $\overline\Omega\subset\HH^n$ totally geodesically in
$\HH^{n+2}$ and take $h=1$ in Theorem \ref{thm:compact}. Then
$H=0$ and the result gives the non-strict form of \eqref{eq:iso}.
We prove that equality cannot occur.

First suppose $\Omega$ is connected. Write
$c=|\partial\Omega|/|\Omega|$ and solve
$\Delta u=c$, $\partial_\eta u=1$. This is exactly the Neumann problem
used above for the normalized constant weight
$h_0=(c/n)^{n-1}$. For the totally geodesic immersion $B_y=\Hess u$
is independent of $y$. On
\[
 E=\{x\in\Omega:w(F(x))=u(x),\ |\nabla u(x)|<1\}
\]
one has $\Hess u\ge0$: total geodesy makes $w\circ F$
geodesically convex, and at a contact the symmetric second
differences of $u$ dominate those of $w\circ F$. Dividing by
the squared geodesic parameter and taking its limit proves the
claim. Thus
$\det(\mathrm{hess}\,u)\le(c/n)^n$ on $E$.
Keeping this determinant in the integration over annular regions, instead of
replacing it by $h_0^{n/(n-1)}$, yields
\[
 \omega_{n+2}(1-s^{n+2})
 \le\pi(1-s^2)\int_E\det(\mathrm{hess}\,u)\dV.
\]
Let $s\uparrow1$. Then
\[
 \omega_n\le\int_E\det(\mathrm{hess}\,u)\dV
 \le(c/n)^n|E|\le(c/n)^n|\Omega|.
\]
Isoperimetric equality forces equality throughout this chain.
Hence $E$ has full measure in $\Omega$, and equality in AM--GM gives
$\Hess u=(c/n)g$ almost everywhere. Continuity makes this identity
valid everywhere. Differentiating it and commuting derivatives gives
$R(X,Y)\nabla u=0$ for all $X,Y$. If $\nabla u\ne0$, take a nonzero
$X\perp\nabla u$ and $Y=\nabla u$; the curvature formula gives
$R(X,Y)\nabla u=-|\nabla u|^2X\ne0$. Thus $\nabla u=0$ everywhere,
contradicting $\Delta u=c>0$.
For more than one component, the component summation is itself strict
when two component volumes are positive. This proves \eqref{eq:iso}.
\end{proof}

\begin{proof}[Optimality of the constants]
The polar metric computed after \eqref{eq:gauss} gives
\[
 |B_R\subset\HH^n|=n\omega_n\int_0^R\sinh^{n-1}r\,\dd r,
 \qquad |\partial B_R|=n\omega_n\sinh^{n-1}R.
\]
Since $\sinh r=r+O(r^3)$,
\[
 |B_R|=\omega_nR^n(1+O(R^2)),\qquad
 |\partial B_R|=n\omega_nR^{n-1}(1+O(R^2)).
\]
The isoperimetric quotient tends to $n\omega_n^{1/n}$.
The same balls, included totally geodesically in $\HH^{n+m}$ with
$1\le m\le4$, and with $h=1$, prove optimality in
Theorem \ref{thm:compact}.

For Corollary \ref{thm:global}, take the complete totally geodesic
$\Sigma=\HH^n\subset\HH^{n+m}$. Fix $R>0$ and a smooth nonincreasing
function $\chi:\RR\to[0,1]$ equal to one on $(-\infty,0]$ and zero
on $[1,\infty)$. The smooth radial functions
$h_\delta(x)=\chi((d(p,x)-R)/\delta)$ are constant near $p$ and
compactly supported. Their $n/(n-1)$ integrals tend to $|B_R|$.
Their gradient integrals are
\[
 \int_0^1-\chi'(t)\,|\partial B_{R+\delta t}|\,\dd t
 \longrightarrow |\partial B_R|,
\]
since $\int_0^1-\chi'=1$. Here $H=0$.
First let $\delta\downarrow0$ and then $R\downarrow0$ to obtain the
same optimal constant.
\end{proof}

\begin{remark}\label{rem:AltProofDom}
Corollary \ref{cor:iso} also follows directly from Proposition \ref{prop:c11-mass}. For connected $\Omega$, set $c=|\partial\Omega|/|\Omega|$, solve $\Delta u=c$, $\partial_\nu u=1$, and let $w$ be the envelope \eqref{eq:envelope} for the inclusion $\overline\Omega\hookrightarrow\HH^n$. The Neumann condition and the Lipschitz bound give $w\le\widetilde u+A\,d(\,\cdot\,,\overline\Omega)^2$ near $\overline\Omega$, where $\widetilde u$ is a $C^2$ extension of $u$. Applying hyperbolic isometries and using the maximality of $w$, as in Section \ref{sec:envelope}, gives the second-difference bound of Lemma \ref{lem:isometric-regularity}, hence $w\in C^{1,1}_{\mathrm{loc}}$. By Lemma \ref{lem:contact-localization}, writing $\Gamma=\{x\in\Omega:w(x)=u(x)\}$, we obtain
\[
 \omega_n
 \le \int_{\HH^n}\det(\mathrm{hess}\,w)\dV
 \le \int_\Gamma\det(\mathrm{hess}\,u)\dV
 \le \left(\frac cn\right)^n|\Omega|.
\]
The last inequality follows from $\Hess u\ge0$ on $\Gamma$ and $\Delta u=c$. Strictness and disconnected domains are treated as above.
\end{remark}

\end{document}